\documentclass[11pt,a4paper]{amsart}
\usepackage[utf8]{inputenc}
\usepackage[T1]{fontenc}
\usepackage{lmodern}
\usepackage{amssymb,mathtools}
\usepackage{booktabs,array,tabularx,multirow}
\usepackage{graphicx}
\usepackage{microtype}
\newcolumntype{L}{>{\raggedright\arraybackslash}X}
\usepackage{enumitem}
\usepackage{thmtools,thm-restate}
\usepackage[dvipsnames]{xcolor}
\usepackage{tikz}
\usetikzlibrary{shapes.misc,arrows.meta}
\usepackage[colorlinks=true,linkcolor=NavyBlue,citecolor=ForestGreen,urlcolor=NavyBlue]{hyperref}
\usepackage[capitalise,nameinlink]{cleveref}

\newtheorem{theorem}{Theorem}[section]
\newtheorem{proposition}[theorem]{Proposition}
\newtheorem{lemma}[theorem]{Lemma}

\theoremstyle{definition}

\newtheorem{assumption}{Assumption}

\crefname{assumption}{Assumption}{Assumptions}
\theoremstyle{remark}
\newtheorem{remark}[theorem]{Remark}

\crefname{question}{Open question}{Open questions}

\newcommand{\cvlaw}{\xrightarrow{\ \mathcal L\ }}  
\numberwithin{equation}{section}
\makeatletter
\renewcommand\paragraph{\@startsection{paragraph}{4}{\z@}{0.8\baselineskip plus 2pt minus 1pt}{-0.5em}{\normalfont\itshape}}
\makeatother

\newcommand{\R}{\mathbb{R}}
\newcommand{\N}{\mathbb{N}}
\newcommand{\Z}{\mathbb{Z}}
\newcommand{\E}{\mathbb{E}}
\renewcommand{\P}{\mathbb{P}}
\newcommand{\1}{\mathbf{1}}
\newcommand{\W}{\mathsf{W}}
\newcommand{\Leb}{\mathrm{Leb}}
\newcommand{\cL}{\mathcal{L}}
\newcommand{\cG}{\mathcal{G}}
\newcommand{\bnu}{\bar\nu}
\newcommand{\lb}{\bar\lambda}
\newcommand{\dd}{\mathrm{d}}
\newcommand{\ip}[2]{\langle #1,#2\rangle}
\newcommand{\eps}{\varepsilon}

\providecommand{\etalchar}[1]{$^{#1}$}
\begin{document}

\title[Bike-sharing on a Poisson--Voronoi tessellation]{A mean-field limit for bike-sharing\\ on a Poisson--Voronoi tessellation}

\author{Hanene Mohamed}
\address{MODAL'X, Univ.\ Paris Nanterre, F-92000 Nanterre, France}
\email{hanene.mohamed@parisnanterre.fr}

\date{\today}

\begin{abstract}
In a bike-sharing system, users pick up a bike at a station, ride it to another station and leave it there, provided a dock is free. We study a model in which the geometry of the city is explicit. The stations are scattered at random over a fixed city, each user walks to the nearest station, the destination of a trip is a random point of the city served by its nearest station, and the duration of a trip grows with the distance travelled. Stations have a finite number of docks, and a rider who finds the destination full rides on to another station. As the number of stations grows while the city stays fixed, we show that the system follows a deterministic evolution. In the limit, a station behaves like a single-server queue whose rates depend on its position and on the area of the zone it serves, and all stations are coupled through the flow of bikes in transit. The main difficulty is that the duration of a trip depends on its destination. We remove it by drawing the duration of a trip at departure and its destination only at arrival, which gives a process with the same law. We also describe the stationary points of the limit: the area of the zone served by a station plays no role in its occupancy law, although it sets the time scale of its dynamics. These stationary points shed light on the question of the operator, who needs to determine the fleet size: the proportion of stations that are empty or full is minimal for an explicit fleet size when the demand is balanced, and an imbalance between the places where trips start and end creates problematic stations that no fleet size can remove. Whether the stationary regime of the finite system converges to these points is left open. Simulations of the finite system agree with these predictions.
\end{abstract}

\maketitle
\vspace{-1.5\baselineskip}
\tableofcontents

\section{Introduction}\label{sec:intro}

\subsection{The model}\label{sec:intro-model}
A bike-sharing system is a closed network: $M$ bikes circulate among $N$ stations, each with a finite number of docks, its capacity. Users arrive at the stations, take a bike if one is available, and ride to another station. The operator chooses the fleet size, through the number $s$ of bikes per station; the main performance indicator is the proportion of \emph{problematic} stations, empty or full, which deprive users of a bike or of a dock. The \emph{dimensioning problem} is to choose $s$ so as to minimise this proportion: too few bikes empty the stations, too many fill them.

\begin{figure}[ht]
\centering
\input{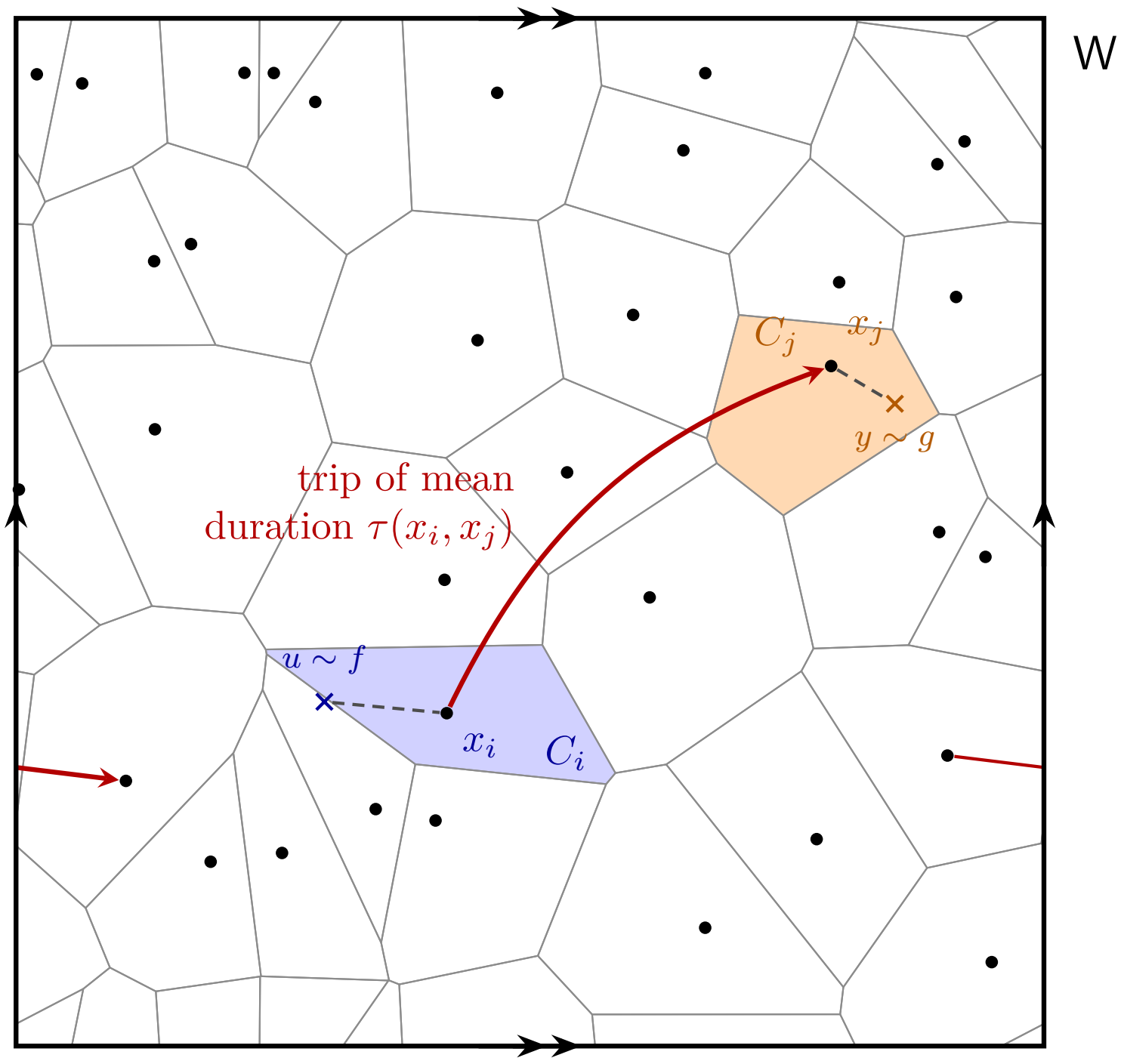}
\caption{The model. The city is the unit torus $\W$: opposite sides, marked by the same arrows, are identified. Stations (dots) generate the Voronoi tessellation. A user appears at $u$, drawn from the density $f$, in the cell $C_i$, walks to its station $x_i$, and rides to the station $x_j$ whose cell contains the destination $y$, drawn from the density $g$; the trip has mean duration $\tau(x_i,x_j)$. Distances are measured on the torus, so a trip may cross the boundary of the square (left and right of the picture).}
\label{fig:model}
\end{figure}

We consider the following geometric version of this system (\cref{fig:model}). The city is the unit torus $\W$. The stations are the points of a Poisson point process of intensity $n$ on $\W$, and each point of the city is served by its nearest station, so that the service zones are the cells of the Voronoi tessellation. A user appears at a random point of the city, with density $f$, and walks to the nearest station; the arrival rate at a station is therefore proportional to the $f$-mass of its cell. The destination of a trip is a random point of the city, with density $g$, and the bike is returned to the station whose cell contains it. The trip has an exponential duration whose mean $\tau(x,y)=t_0+\kappa\,d(x,y)/v$ grows linearly with the distance between the two stations. Stations may have different capacities, and a rider who reaches a full station starts a new trip from there. The limit $n\to\infty$ is a \emph{densification} limit: the city is fixed, the cells shrink at rate $n^{-1/2}$, and trips keep a length of order one. Around a typical station, rescaled by $\sqrt n$, the stations look like a stationary Poisson process of $\R^2$.

\subsection{Related work}\label{sec:related}

\paragraph{Mean-field models of bike-sharing.} Closed queueing networks have long been used to dimension vehicle-sharing systems; George and Xia~\cite{GX11} describe the availability of vehicles at the stations of a closed network of product form as a function of the fleet size, and Benjaafar, Wu, Liu and Gunnarsson~\cite{BWLG22} give explicit bounds on the number of vehicles needed to meet a target service level. Raviv and Kolka~\cite{RK13} measure the expected number of dissatisfied users at a single station, and Freund, Henderson and Shmoys~\cite{FHS22} use this criterion to allocate the docks among the stations, on data from several North American systems; see~\cite{LMW18} for a survey of fleet dimensioning and rebalancing. Fricker and Gast~\cite{FG16} introduced the homogeneous mean-field model: $N$ identical stations, Poisson arrivals of users at rate $\lambda$, trips of exponential duration with mean $1/\mu$ to a uniformly chosen station, capacity $c$, and rerouting of the riders who find a full station. Since the duration of a trip does not depend on its destination, the destination can be drawn at the end of the trip, and the rate at which bikes arrive at a station is a function of the number of bikes in transit, hence of the empirical measure of the station states. As $N\to\infty$ with $M/N\to s$, the proportion of stations with $k$ bikes converges to the solution of a nonlinear equation in which each station is an M/M/1/$c$ queue fed by the bikes in transit. At equilibrium, the number of bikes at a station has a truncated geometric law, whose parameter is fixed by the conservation of bikes, and the proportion of problematic stations is minimal for $s^*=c/2+\lambda/\mu$. A complete probabilistic proof, by tightness, identification of the limit points and uniqueness, is given in~\cite[Chapter~1]{Moh25}. Heterogeneous stations, with rates and routing probabilities that depend on the station, are treated in~\cite{FGM12} under the assumption that the relative utilisations of the stations converge to a law with finite support. Tao and Pender~\cite{TP21} prove a mean-field limit and a central limit theorem for the number of stations with $k$ bikes, with finite capacities, and apply them to Citi Bike data; fluid and diffusion limits of closed networks modelling bike-sharing are studied in~\cite{LQF17}, and an averaging principle for free-floating car-sharing in~\cite{FMR25}. For ridesharing, Braverman, Dai, Liu and Ying~\cite{BDLY19} model the system as a closed queueing network over finitely many regions and prove the convergence of the process and of its stationary distribution to a fluid limit, which they use to optimise the routing of empty cars. Fricker and Tibi~\cite{FT17} consider closed Jackson networks with two types of nodes, single-server stations, whose capacities may be finite or infinite, and infinite-server routes, whose mean durations may depend on the route. A rider who finds a station full is rerouted according to the blocking and rerouting protocol of Economou and Fakinos~\cite{EF98}, under which the stationary distribution has product form for any routing matrix~\cite[Theorem~3.1]{FT17}. By equivalence of ensembles, they prove that finitely many nodes are asymptotically independent at stationarity, with explicit marginals, truncated geometric for the stations of finite capacity~\cite[Theorems~4.1 and~4.2]{FT17}. In all these works, the stations are abstract nodes and the geometry of the city plays no role.

\paragraph{Stochastic geometry of communication networks.} The idea of attaching each user to the nearest station of a Poisson point process and computing performance through the typical Voronoi cell goes back to Baccelli, Klein, Lebourges and Zuyev~\cite{BKLZ97} and to Baccelli and Zuyev~\cite{BZ96}. Poisson--Voronoi tessellations with a spatially varying intensity, as allowed by our assumptions, model telecommunication networks at a national scale~\cite{FGS08}. In~\cite{BKLZ97}, the number of subscribers in a typical cell is a Poisson variable mixed by the cell area, whose variance involves the variance $0.280$ of the normalised area of the typical cell; the number of users who arrive at a typical station in our model has the same structure. The calls between stations of~\cite[Sections~2.3 and~3.2]{BKLZ97} have a duration that depends on the distance, as our trips do, but there is neither a capacity constraint nor a conserved quantity. More recently, Baccelli and Jhawar~\cite{BJ25} and Jhawar and Baccelli~\cite{JB26} studied dynamical Poisson--Voronoi tessellations, in which a user stays attached to the closest of a family of moving stations, by Palm calculus at handover epochs. Their \emph{dual} dynamical model~\cite[Remark~1]{JB26}, with fixed stations and a moving user, has the same local geometry as our model: around a typical station rescaled by $\sqrt n$, the stations form a stationary Poisson process of $\R^2$, and trips cross cell boundaries at the handover intensity.

\paragraph{Related techniques.} Three features of the proof have counterparts in other settings. First, the bikes in transit are recorded by origin and departure time, so that the state contains an age-structured measure; this is the device used by Kaspi and Ramanan~\cite{KR11} for many-server queues with general service times, where the limit is a pair of coupled integral equations. Second, the arrival rate at a station is an integral, against past departures, of a kernel that depends on the positions of the two stations and on the elapsed time; the limit couples the station states through a Volterra equation for the departure flux, as for mean-field Hawkes processes~\cite{DFH16,Che17}, and in particular their spatially extended versions~\cite{CDLO19}, in which the neurons have positions and the interaction depends on them. Third, the kernel is singular on the diagonal, since a trip between two nearby stations has a short duration; singular spatial weights in mean-field limits of diffusions are treated by Lu\c{c}on and Stannat~\cite{LS14}. In our case the singularity is removed by integrating in time. Finally, the stations are not exchangeable, since they carry positions, areas and capacities. Mean-field limits for queueing networks go back to~\cite{BKK92}; for nodes made non-exchangeable by a spatial structure, mean-field approximations of load balancing on spatial graphs are obtained by coupling in~\cite{RM24}. For diffusions whose interaction weights are given by a graphon, the limit obtained by Bayraktar, Chakraborty and Wu~\cite[Theorem~3.1]{BCW23} is likewise a family of laws indexed by a label, a point of $[0,1]$ there, the position, area and capacity of a station here.

\subsection{Contribution}\label{sec:contribution}
The mean-field limits of~\cite{FG16,FGM12} rely on trip durations that do not depend on the destination, and have no spatial structure; the product form of~\cite{FT17} allows route-dependent durations but describes the stationary regime only; the stochastic-geometry models of~\cite{BKLZ97,JB26} have a spatial structure but neither capacities nor a conserved number of vehicles. We are not aware of a mean-field limit for a closed network in which the stations carry a random geometry and the travel times depend on the distance. This paper fills this gap. It complements~\cite{FG16,FGM12}, which correspond to a constant trip duration ($\kappa=0$) and to stations that all have normalised area one, as for a square lattice: if moreover $f=g=1$ and the capacity is constant, \eqref{L1} is the limit equation of~\cite{FG16} (\cref{sec:equations}); for general $f$ and $g$, the stationary point of \cref{prop:stationary} has the form of the equilibrium of the inhomogeneous model of~\cite{FGM12}, with relative utilisations proportional to $g/f$, whose law need not have finite support. The proof follows the classical scheme of tightness, identification of the limit points and uniqueness, as in the proof given for the homogeneous model in~\cite[Chapter~1]{Moh25}; the new ingredients are the sampling of destinations at arrival, the control of the singular kernel and of the unbounded areas.
\begin{enumerate}[label=(\roman*),leftmargin=2.5em]
\item \emph{Mean-field limit.} For any deterministic sequence of station configurations whose cells become small and whose positions, normalised cell areas and capacities have a limiting joint law, the empirical measure of (position, normalised cell area, capacity, number of bikes) and the empirical measure of the bikes in transit, recorded by origin and departure time, converge in probability, uniformly on compact time intervals, to the unique solution of a deterministic system (\cref{thm:main}). The limit is an M/M/1/$c$ equation indexed by position, area and capacity, coupled through a Volterra equation for the departure flux. The density of stations may vary in space, as in real systems, and Poisson stations with a continuous positive intensity and independent capacities satisfy these assumptions (\cref{cor:random}).
\item \emph{Destinations drawn at arrival.} The duration of a trip depends on its destination, so the destination cannot be drawn at the end of the trip as in~\cite{FG16}. We reverse the order of sampling: the duration is drawn at departure from its marginal law, a mixture of exponentials, and the destination at arrival from its conditional law given the duration. The resulting process has the same law as the original one, and it is a Markov process whose arrival rates are functionals of the empirical measures (\cref{lem:samelaw,prop:compensators}).
\item \emph{Singular kernel and unbounded areas.} The rate $v/(\kappa d)$ of a trip between two nearby stations is unbounded when $t_0=0$; it is controlled after integration in time, using $\int_\W\dd z/d(z,x)<\infty$, which holds in dimension at least two. When $t_0>0$, the kernel is bounded and this step is immediate. The law $\Gamma$ of the cell areas has unbounded support; it is handled by uniform integrability. For Poisson stations, possibly with a spatially varying intensity, we give a self-contained proof of the law of large numbers for the cell areas on the torus (\cref{prop:geometry}).
\item \emph{Equilibria.} The stationary points of the limit are explicit, and the load parameter exists and is unique for any positive continuous densities $f$ and $g$ (\cref{prop:stationary}). Their occupancy laws do not depend on the cell area, which multiplies both rates of a station and thus sets the time scale of its dynamics; simulations of the finite system agree with both facts (\cref{sec:numerics}). The convergence of the stationary regime of the finite system to these points is not proved here (\cref{sec:discussion}).
\item \emph{Dimensioning.} At the stationary point of the limit, the proportion of problematic stations is a function $P(s)$ of the fleet size, which attains its minimum (\cref{thm:dimensioning}). It is bounded below by the average of $2/(c+1)$ over the capacities, and by a measure of the imbalance between $f$ and $g$ which does not depend on $s$ nor on the capacities. When $f=g$, the bound is attained at the unique optimum $s^*=\frac12\int c\,\dd\bnu+\Lambda_g$, and $P$ is quadratic near $s^*$ with an explicit curvature, which is small for large capacities. Under a small imbalance, the minimal proportion exceeds the bound by an explicit quadratic form in the logarithm of $g/f$, the part of the problematic stations that only a regulation of the bikes can remove. This extends the homogeneous optimum $s^*=c/2+\lambda/\mu$ of~\cite{FG16}.
\end{enumerate}

\subsection{Notation}\label{sec:notation}
\paragraph{Geometry.} $\W=\R^2/\Z^2$ is the unit torus, with distance $d$ and Lebesgue measure $\Leb$; $B(x,r)$ is the closed ball of centre $x$ and radius $r$. The stations are $x_1,\dots,x_N$, with Voronoi cells $C_i=\{y\in\W:\ d(y,x_i)\le d(y,x_k)\ \forall k\}$ and \emph{normalised areas} $a_i=N\,|C_i|$, so that $\frac1N\sum_ia_i=1$. We write $\eps_N=\max_i\operatorname{diam}C_i$. The densities $f$ and $g$ of the origins and destinations of trips are continuous probability densities on $\W$, with moduli of continuity $\omega_f,\omega_g$, and
\[
\varphi_i=N\int_{C_i}f,\qquad \psi_i=N\int_{C_i}g,\qquad \gamma_i=\frac{\psi_i}N,
\]
so that $\sum_i\varphi_i=\sum_i\psi_i=N$. Station $i$ has a capacity $c_i\in\{1,\dots,C\}$, its number of docks, where $C$ is a fixed bound. The mark of station $i$ is $(x_i,a_i,c_i)\in\mathsf Y:=\W\times(0,\infty)\times\{1,\dots,C\}$, and $\nu^N=\frac1N\sum_i\delta_{(x_i,a_i,c_i)}$. Its limit $\bnu$ is a probability measure on $\mathsf Y$, written $\bnu(\dd x,\dd a,\dd c)=\ell(x)\,\dd x\,\kappa_x(\dd a,\dd c)$, and $\Gamma_x=\ell(x)\kappa_x$ (\cref{ass:G}). In the homogeneous case, $\bnu=\Leb\otimes\Gamma\otimes\delta_c$, where $\Gamma$ is a probability measure on $(0,\infty)$ with mean $1$ and $c$ the common capacity.

\paragraph{Dynamics.} $\lb>0$ is the arrival rate of users per station, $M=M_N$ the number of bikes and $s=\lim M_N/N$. The mean trip duration is $\tau(x,y)=t_0+\kappa\,d(x,y)/v$, with $t_0,\kappa\ge0$, $t_0+\kappa>0$ and $v>0$; $\tau_{kj}=\tau(x_k,x_j)$ and $\bar\tau=t_0+\kappa\sqrt2/(2v)$ is an upper bound for $\tau$. $X_i(t)\in\{0,\dots,c_i\}$ is the number of bikes at station $i$, and $E=\{(x,a,c,k)\in\mathsf Y\times\N:\ k\le c\}$ is the space of (position, area, capacity, number of bikes).

\paragraph{Queues.} For $c\in\N^*$ and $\alpha,\lambda\ge0$, $Q_c[\alpha,\lambda]$ is the generator of the M/M/1/$c$ queue on $\{0,\dots,c\}$, with transitions $k\to k+1$ at rate $\alpha$ for $k<c$ and $k\to k-1$ at rate $\lambda$ for $k>0$. Probability vectors are row vectors, so that the forward equation reads $u'=uQ$. For $\rho>0$, $\pi_\rho=\pi_{\rho,c}$ is the truncated geometric law $\pi_\rho(k)=\rho^k/\sum_{\ell=0}^c\rho^\ell$ on $\{0,\dots,c\}$, the stationary law of $Q_c[\alpha,\lambda]$ with $\rho=\alpha/\lambda$, and $m(\pi_\rho)=\sum_kk\,\pi_\rho(k)$ is its mean. The probability that such a queue is empty or full is
\[
\phi_c(\rho)=\pi_{\rho,c}(0)+\pi_{\rho,c}(c)=\frac{1+\rho^c}{\sum_{\ell=0}^c\rho^\ell},
\qquad\text{and}\qquad w_c=\frac{c(c-1)}{3(c+1)}.
\]

\paragraph{Measures and functions.} $\mathcal M_F(S)$ is the set of finite Borel measures on a Polish space $S$, with the weak topology, and $\ip{m}{F}=\int F\,\dd m$. $C_b(S)$ is the set of bounded continuous functions on $S$. For $F$ defined on $E$, $\nabla^\pm F(x,a,c,k)=F(x,a,c,k\pm1)-F(x,a,c,k)$, whenever $0\le k\pm1\le c$.

\paragraph{Asymptotic notation.} All limits are taken as $N\to\infty$ (or $n\to\infty$). For positive sequences, $x_N\sim y_N$ means $x_N/y_N\to1$; $x_N=o(y_N)$ means $x_N/y_N\to0$; $x_N=O(y_N)$ and $x_N\lesssim y_N$ mean $|x_N|\le Cy_N$, respectively $x_N\le Cy_N$, for a constant $C$ independent of $N$. Unless stated otherwise, constants $C$ may depend on $T,\lb,c,s,f,g,t_0,\kappa,v$ and $\Gamma$, and may change from line to line.

\subsection{Main results}\label{sec:main}
The assumptions on the geometry and on the initial condition (\cref{ass:G,ass:I}), the limit system~\eqref{L1}--\eqref{L3} and the transit measure~\eqref{eq:beta} are stated in \cref{sec:model,sec:limit}. The system has a unique bounded solution (\cref{thm:wellposed}). We equip the path space
\[
\mathbb D_T:=D\big([0,T],\ \mathcal M_F(E)\times\mathcal M_F(\W\times[0,T])\big)
\]
with the Skorokhod topology. The empirical measures $\mu^N_t$ and $\beta^N_t$ of the station states and of the bikes in transit are defined in~\eqref{eq:empirical}.

\begin{restatable}[Mean-field limit]{theorem}{mainthm}\label{thm:main}
Let $(x_i)_{i\le N}$ be deterministic configurations of pairwise distinct points of $\W$ satisfying \cref{ass:G}, let the dynamics be as in \cref{sec:dynamics}, and let the initial conditions satisfy \cref{ass:I}. Then for every $T>0$,
\[
(\mu^N_t,\beta^N_t)_{0\le t\le T}\ \longrightarrow\ (\mu_t,\beta_t)_{0\le t\le T}\qquad\text{in probability in }\mathbb D_T,
\]
where $\mu_t(\dd x,\dd a,\dd c,\{k\})=u_t(x,a,c,k)\,\bnu(\dd x,\dd a,\dd c)$ and $\beta_t$ are given by the unique bounded solution of~\eqref{L1}--\eqref{L3} and by~\eqref{eq:beta}. Since the limit is continuous, for every $F\in C_b(E)$,
\[
\sup_{t\le T}\Big|\frac1N\sum_{i=1}^NF\big(x_i,a_i,c_i,X_i(t)\big)-\int F\,\dd\mu_t\Big|\longrightarrow0\qquad\text{in probability.}
\]
\end{restatable}

In words, a station located at $x$, whose cell has normalised area $a$ and whose capacity is $c$, behaves in the limit like an M/M/1/$c$ queue with service rate $a\lb f(x)$, the rate of users, and Poisson arrivals of bikes at rate $a\alpha_t(x)$. The area multiplies both rates and therefore acts as a time scale.

\begin{restatable}[Poisson--Voronoi stations]{corollary}{corrandom}\label{cor:random}
Let $\ell$ be a continuous probability density on $\W$ with $\min_\W\ell>0$. Let the stations be the points of a Poisson process of intensity $n\ell$ on $\W$, let their capacities be independent, with a law $\varsigma$ on $\{1,\dots,C\}$, independent of the positions and of the dynamics, and let $n\to\infty$. Assume that the initial condition satisfies \cref{ass:I} with convergence in probability under the joint law of the stations and of the initial state (for instance, all bikes parked at time $0$, with $X_i(0)=\min(x_0,c_i)$ for all $i$, or with independent $X_i(0)$ as below \cref{ass:I}). Then the conclusion of \cref{thm:main} holds, with
\[
\bnu(\dd x,\dd a,\dd c)=\ell(x)\,\dd x\,\Gamma^{(\ell(x))}(\dd a)\,\varsigma(\dd c),
\]
where $\Gamma$ is the law of the area of the typical cell of a Poisson--Voronoi tessellation of intensity one in $\R^2$ and $\Gamma^{(\lambda)}$ is the law of $A/\lambda$ when $A$ has law $\Gamma$. In the homogeneous case $\ell\equiv1$, $\bnu=\Leb\otimes\Gamma\otimes\varsigma$.
\end{restatable}

Denser regions have smaller cells: near $x$, the normalised areas have law $\Gamma^{(\ell(x))}$, with mean $1/\ell(x)$. The law $\Gamma$ has mean $1$; an explicit integral expression for it is given by Calka~\cite{Cal03}, and its variance, computed numerically by Gilbert~\cite{Gil62}, is approximately $0.280$. It does not depend on $n$, and, in the homogeneous case, only the dimensionless parameters $(\Lambda,c,s)$ defined below enter the limit, together with $\Gamma$.

\begin{restatable}[Stationary points]{proposition}{propstationary}\label{prop:stationary}
Assume $f,g>0$. The stationary points of~\eqref{L1}--\eqref{L3} are exactly
\[
u(x,a,c,\cdot)=\pi_{\rho(x),c},\qquad \rho(x)=\vartheta\,\frac{g(x)}{f(x)},\qquad \alpha(x)=\theta(x)=\lb\vartheta\,g(x),
\]
where $\vartheta>0$ is the unique solution of
\begin{equation}\label{eq:theta}
s=\int_{\mathsf Y} m\big(\pi_{\vartheta g(x)/f(x),\,c}\big)\,\bnu(\dd x,\dd a,\dd c)+\vartheta\,\Lambda_g,
\end{equation}
with $\Lambda_g=\lb\iint_{\W^2}g(z)g(y)\,\tau(z,y)\,\dd z\,\dd y$.
In particular, the occupancy law of a station depends on its position and on its capacity, but not on the area of its cell. In the homogeneous case $\bnu=\Leb\otimes\Gamma\otimes\delta_c$ with $f=g=1$, $\rho\equiv\vartheta$ solves $s=\rho\Lambda+m(\pi_{\rho,c})$ with $\Lambda=\lb(t_0+\kappa\bar\delta/v)$, where $\bar\delta=\big(\sqrt2+\ln(1+\sqrt2)\big)/6$ is the mean distance between two independent uniform points of $\W$.
\end{restatable}

The parameter $\Lambda$ is the mean number of users who arrive at a station during a mean trip, the analogue of $\lambda/\mu$ in~\cite{FG16}; it does not depend on $N$. By \cref{prop:stationary}, the fleet size $s$ determines the load $\vartheta=\vartheta(s)$, and the proportion of problematic stations at the stationary point is
\begin{equation}\label{eq:P}
P(s)=\int_{\mathsf Y}\phi_c\Big(\vartheta(s)\,\frac{g(x)}{f(x)}\Big)\,\bnu(\dd x,\dd a,\dd c).
\end{equation}
The next result solves the dimensioning problem for the stationary point of the limit; whether the stationary regime of the finite system converges to this point is open; see \cref{sec:discussion}.

\begin{restatable}[Optimal fleet size]{theorem}{thmdimensioning}\label{thm:dimensioning}
Assume $f,g>0$ and $\bnu(c\ge2)>0$, and let $\rho_s(x)=\vartheta(s)g(x)/f(x)$ and
\[
P_{\min}=\int_{\mathsf Y}\frac2{c+1}\,\bnu(\dd x,\dd a,\dd c).
\]
\begin{enumerate}[label=\textup{(\roman*)},leftmargin=2.2em]
\item The function $P$ is continuous on $(0,\infty)$, $P(s)\to1$ as $s\to0$ and as $s\to\infty$, and $P$ attains its minimum.
\item For every $s>0$,
\[
P(s)\ \ge\ \int_{\mathsf Y}\max\Big\{\frac2{c+1},\ 1-\min\Big(\rho_s(x),\frac1{\rho_s(x)}\Big)\Big\}\,\dd\bnu\ \ge\ P_{\min},
\]
and $P(s)=P_{\min}$ if and only if $\rho_s=1$ for $\bnu$-almost every $(x,a,c)$ with $c\ge2$.
\item If $f=g$, then $P$ has a unique minimiser
\[
s^*=\frac12\int_{\mathsf Y}c\,\bnu(\dd x,\dd a,\dd c)+\Lambda_g,\qquad P(s^*)=P_{\min},
\]
and, as $s\to s^*$,
\[
P(s)=P_{\min}+K\,(s-s^*)^2+O\big(|s-s^*|^3\big),\qquad K=\frac{\int w_c\,\dd\bnu}{2\big(\int\frac{c(c+2)}{12}\,\dd\bnu+\Lambda_g\big)^2}.
\]
\item Let $h$ be a bounded measurable function on $\W$, and let $f=f_\eps$, $g=g_\eps$ satisfy $g_\eps/f_\eps=e^{\eps h}$, for $\eps\in(0,1]$. Let $\bar h=\int w_c\,h(x)\,\bnu(\dd x,\dd a,\dd c)\big/\!\int w_c\,\dd\bnu$. There is a constant $C'$, depending only on $C$, $\|h\|_\infty$ and $\bnu$, such that
\[
\Big|\min_{s>0}P(s)-P_{\min}-\frac{\eps^2}2\int_{\mathsf Y}w_c\,\big(h(x)-\bar h\big)^2\,\bnu(\dd x,\dd a,\dd c)\Big|\le C'\eps^3,
\]
every minimiser $s^*_\eps$ satisfies $|\log\vartheta(s^*_\eps)+\eps\bar h|\le C'\eps^{3/2}$, and there is $\eps_0>0$, depending only on $C$, $\|h\|_\infty$ and $\bnu$, such that the minimiser is unique for $\eps\le\eps_0$.
\end{enumerate}
\end{restatable}

In words, the fleet size can balance the stations only on average. When the demand is balanced, the optimal fleet fills the docks to one half, plus the bikes in transit, and the minimal proportion of problematic stations is the average of $2/(c+1)$; this is the optimum $s^*=c/2+\lambda/\mu$ of~\cite{FG16}, now with heterogeneous capacities and a spatial demand. The criterion is the proportion of problematic stations, as in~\cite{FG16}, rather than a target service level as in~\cite{BWLG22}; at a station, $\phi_c$ plays the role of the dissatisfaction functions of~\cite{RK13,FHS22}. When the demand is not balanced, the bound $1-\min(\rho,1/\rho)$ of (ii) and the excess of (iv) do not vanish at any $s$, and they do not decrease with the capacities.

\subsection{Outline}
\Cref{sec:model} defines the model and the assumptions and collects the results from the literature used in the proofs. \Cref{sec:limit} introduces the limit system and proves its well-posedness. \Cref{sec:reorder} contains the construction in which destinations are drawn at arrival and computes the intensities of the resulting process. \Cref{sec:estimates} gives a priori estimates, and \cref{sec:proof} proves \cref{thm:main} and \cref{cor:random}. \Cref{sec:stationary} derives the stationary points and solves the dimensioning problem, \cref{sec:numerics} compares the limit with simulations of the finite system, and \cref{sec:discussion} discusses the interchange of limits and the modelling assumptions. \Cref{app:geometry} proves the law of large numbers for the cells of Poisson stations.

\section{Model, assumptions and tools}\label{sec:model}

\subsection{Geometry}\label{sec:geometry}
The city is the unit torus $\W$, and lengths are measured in units of the side of the city. The stations are $N$ pairwise distinct points $x_1,\dots,x_N$ of $\W$; the case of interest is a Poisson point process $\Phi$ of intensity $n$ on $\W$, with $N=|\Phi|$. The limit is a densification limit: $N\to\infty$ while the city is fixed. Cells have diameter of order $N^{-1/2}$, while trips keep a length of order one, so that each station exchanges bikes with all the others with probabilities of order $1/N$. In physical units, for a city of side $\ell_\W$, the station intensity is $\lambda_s=n/\ell_\W^2$, and distances computed on $\W$ are multiplied by $\ell_\W$.

\begin{assumption}[Geometry and capacities]\label{ass:G}
There is a probability measure $\bnu$ on $\mathsf Y$ such that:
\begin{enumerate}[label=(G\arabic*),leftmargin=3em]
\item $\nu^N\to\bnu$ weakly on $\mathsf Y$, and $\frac1N\sum_ia_i^2\to\int a^2\,\dd\bnu<\infty$;
\item $\eps_N\to0$;
\item $\bnu(\dd x,\dd a,\dd c)=\ell(x)\,\dd x\,\kappa_x(\dd a,\dd c)$, where $\ell$ is a probability density on $\W$ and $\kappa_x$ a probability kernel, and, with $\Gamma_x:=\ell(x)\kappa_x$,
\[
\bar m_2:=\operatorname*{ess\,sup}_{x\in\W}\int a^2\,\Gamma_x(\dd a,\dd c)<\infty .
\]
\end{enumerate}
\end{assumption}
The density $\ell$ is the limiting density of the stations, and $\kappa_x$ is the joint law of the normalised area and of the capacity of the stations near $x$. Since the cells tile the city, the areas are tied to the density of stations: the area-weighted measure $a\,\bnu$ has the Lebesgue measure as its first marginal.

\begin{lemma}[Area measure]\label{lem:area}
Under (G1) and (G2), for every bounded measurable function $h$ on $\W$,
\[
\int a\,h(x)\,\bnu(\dd x,\dd a,\dd c)=\int_\W h(x)\,\dd x .
\] Under (G3), this means that $\int a\,\Gamma_x(\dd a,\dd c)=1$ for almost every $x$.
\end{lemma}
\begin{proof}
For $h$ continuous, $\frac1N\sum_ia_ih(x_i)=\sum_i|C_i|\,h(x_i)=\int_\W h+O(\omega_h(\eps_N))$, where $\omega_h$ is the modulus of continuity of $h$. By (G1), the left-hand side converges to $\int a\,h\,\dd\bnu$, the second moments being bounded, which gives uniform integrability of $a$. A monotone class argument extends the identity to bounded measurable $h$.
\end{proof}

In the homogeneous case, $\ell\equiv1$, $\Gamma_x=\Gamma\otimes\varsigma$ for a law $\varsigma$ of the capacities, and $\bar m_2=\int a^2\,\Gamma(\dd a)$. Real station networks are denser in the centre than at the periphery, and the larger the density, the smaller the cells: for stations forming a Poisson process with intensity $n\ell(x)$, \cref{prop:geometry} gives (G1)--(G3) with $\kappa_x$ the law of $(A/\ell(x),c)$, where $A$ has law $\Gamma$.

\begin{proposition}[Poisson stations]\label{prop:geometry}
Let $\ell$ be a continuous probability density on $\W$ with $\ell_{\min}:=\min_\W\ell>0$. Let the stations be a Poisson process of intensity $n\ell$ on $\W$, with independent capacities of law $\varsigma$ on $\{1,\dots,C\}$, independent of the positions. Let $\Gamma$ be the law of the area of the typical cell of a Poisson--Voronoi tessellation of intensity one in $\R^2$, and, for $\lambda>0$, let $\Gamma^{(\lambda)}$ be the law of $A/\lambda$ when $A$ has law $\Gamma$. Then, as $n\to\infty$, (G1) and (G2) hold in probability with
\[
\bnu(\dd x,\dd a,\dd c)=\ell(x)\,\dd x\,\Gamma^{(\ell(x))}(\dd a)\,\varsigma(\dd c),
\]
which satisfies (G3) with $\bar m_2=\int a^2\,\Gamma(\dd a)/\ell_{\min}$: $\nu^N\to\bnu$ weakly in probability, $\frac1N\sum_ia_i^2\to\int a^2\,\dd\bnu=\int a^2\,\Gamma(\dd a)\int_\W\ell(x)^{-1}\,\dd x$ in probability, and
\[
\P\Big(\eps_N\le5\sqrt{\log N/(\ell_{\min}N)}\Big)\longrightarrow1 .
\]
In the homogeneous case $\ell\equiv1$, $\bnu=\Leb\otimes\Gamma\otimes\varsigma$.
\end{proposition}
The proof is given in \cref{app:geometry}. Since the window is fixed and the intensity grows, the ergodic theorem for stationary point processes, which concerns a growing window at fixed intensity, does not apply directly; we use instead a local coupling of the torus with the plane and the Mecke formula.

\begin{remark}[Station density and demand]\label{rem:density}
The density $\ell$ of the stations and the density $f$ of the demand are separate parameters of the model. Since $\Gamma$ has mean $1$, the cells of the stations located near $x$ have mean normalised area $1/\ell(x)$, and these stations receive users at the mean rate $\lb f(x)/\ell(x)$. The demand of a station is thus proportional to the area of its cell among neighbouring stations, for which $\ell$ and $f$ are nearly the same, whereas across the city the cells are small where the stations are dense. In particular, if the operator places the stations in proportion to the demand, $\ell=f$, then all stations have the same mean demand $\lb$, and the mean area of a cell is inversely proportional to the density of the demand. At a stationary point, the load of a station at $x$ is $\vartheta g(x)/f(x)$ (\cref{prop:stationary}); the density $\ell$ enters only through the weight $\ell(x)\,\dd x$ given to the location $x$ in the conservation law~\eqref{eq:theta} and in the proportion $P(s)$ of problematic stations (\cref{thm:dimensioning}).
\end{remark}

\subsection{Dynamics}\label{sec:dynamics}
Station $i$ holds at most $c_i$ bikes, where $c_i\in\{1,\dots,C\}$ is its capacity, that is, its number of docks. Fix $\lb>0$, the mean number of user arrivals per station and per unit time, and the mean trip durations
\[
\tau(x,y)=t_0+\frac{\kappa}{v}\,d(x,y),\qquad t_0,\kappa\ge0,\ t_0+\kappa>0,\ v>0,\qquad \tau_{kj}=\tau(x_k,x_j),
\]
where $t_0$ is a fixed docking and undocking time (possibly $0$), $v$ the speed and $\kappa$ a detour factor; the case $\kappa=0$, $t_0=1/\mu$ is the constant mean duration of~\cite{FG16}. From station $k$, the destination is $j\neq k$ with probability
\[
p_{kj}=\frac{\gamma_j}{1-\gamma_k}=\frac{\psi_j}{N(1-\gamma_k)} .
\]
This is the model in which a destination point $Y$ with density $g$ is mapped to its nearest station, a point falling in the cell of the origin (an event of probability $\gamma_k$) being redrawn.

The $N$-th system has $M=M_N$ bikes. All clocks below are independent.
\begin{itemize}[leftmargin=2em]
\item \emph{Departures.} Users arrive at station $k$ according to a Poisson process with rate $\lb\varphi_k$. If $X_k>0$, the user takes a bike, $X_k$ decreases by one and a \emph{leg} starts, with origin $k$, destination $J$ drawn from $p_{k\cdot}$ and duration $\tau_{kJ}\mathcal E$, where $\mathcal E$ is a standard exponential variable. Otherwise the user leaves.
\item \emph{Arrivals.} When a leg with destination $j$ ends, $X_j$ increases by one if $X_j<c_j$; otherwise the rider is \emph{rerouted}: a new leg starts from $j$, with destination drawn from $p_{j\cdot}$ and duration $\tau_{jJ'}\mathcal E'$.
\end{itemize}
Legs are labelled $b=1,2,\dots$ in order of creation; leg $b$ has origin $k_b$, creation time $u_b$, destination $J_b$ and variable $\mathcal E_b$. Let $\cL(t)$ be the set of legs in transit at time $t$, so that $|\cL(t)|=M-\sum_kX_k(t)$. The process $\big(X(t),\{(k_b,u_b,J_b)\}_{b\in\cL(t)}\big)$ is a Markov jump process; it does not explode, since its total jump rate is at most $\lb N+M\max_{k\neq j}\tau_{kj}^{-1}<\infty$, the stations being distinct.

When $f=g=1$, the dimensionless parameter
\[
\Lambda=\lb\Big(t_0+\frac{\kappa\bar\delta}{v}\Big),\qquad
\bar\delta=\iint_{\W^2}d(x,y)\,\dd x\,\dd y=\frac{\sqrt2+\ln(1+\sqrt2)}{6},
\]
is the mean number of users who arrive at a station during a mean trip. It does not depend on $N$: in physical units, the mean trip length $\bar\delta\,\ell_\W$ is set by the size of the city, not by the station density.

\subsection{Initial condition and empirical measures}
Define
\begin{equation}\label{eq:empirical}
\mu^N_t=\frac1N\sum_{i=1}^N\delta_{(x_i,a_i,c_i,X_i(t))},\qquad
\beta^N_t=\frac1N\sum_{b\in\cL(t)}\delta_{(x_{k_b},u_b)},
\end{equation}
elements of $\mathcal M_F(E)$ and of $\mathcal M_F(\W\times[0,T])$ respectively.
Thus $\beta^N_t$ records the bikes in transit by origin and departure time, and not by destination.

\begin{assumption}[Initial condition]\label{ass:I}
As $N\to\infty$, the number of bikes satisfies $M_N/N\to s\in(0,\infty)$, and there is a measurable kernel $u_0$ from $\mathsf Y$ to the probability measures on $\N$, with $u_0(x,a,c,\cdot)$ carried by $\{0,\dots,c\}$, such that, in probability,
\[
\mu^N_0\longrightarrow\mu_0:=\bnu(\dd x,\dd a,\dd c)\,u_0(x,a,c,\cdot).
\] Moreover, one of the following holds.
\begin{enumerate}[label=(I\arabic*),leftmargin=3em]
\item All bikes are parked at time $0$: $\sum_kX_k(0)=M$, so that $\beta^N_0=0$. We then set $s_0\equiv0$.
\item The $M-\sum_kX_k(0)$ bikes that are not parked at time $0$ are legs created at time $0$, with given origins $k_b$ and independent destinations drawn from $p_{k_b\cdot}$, and $\beta^N_0\to s_0(z)\,\dd z\otimes\delta_0$ in probability, for a bounded measurable density $s_0\ge0$.
\end{enumerate}
In both cases, $s=\int\sum_kk\,u_0(x,a,c,k)\,\bnu(\dd x,\dd a,\dd c)+\int s_0$.
\end{assumption}
Case (I1) is the natural one, and it is the case simulated in \cref{sec:numerics}, where $X_i(0)=7$ for all $i$. The initial occupancies need not be the same at all stations: for instance, (I1) holds if, given the stations, the $X_i(0)$ are independent with law $u_0(x_i,a_i,c_i,\cdot)$, for a kernel $u_0$ continuous in $(x,a)$, by the law of large numbers and (G1); the number of bikes is then $M=\sum_iX_i(0)$. In case (I1), $s=\int\sum_kk\,u_0\,\dd\bnu$ can take any value in $(0,\int c\,\dd\bnu]$. Case (I2) allows any fleet size, in particular larger ones, and a start from a state in which part of the fleet is riding. The legs in transit at time $0$ are taken of age $0$ because the trip durations are mixtures of exponentials, hence not memoryless: their law at time $0$ must specify how long they have been running.

\subsection{Results from the literature}\label{sec:literature}
To keep the paper self-contained, we state the general results used in the proofs, in the form in which they are used.

\paragraph{Tightness in the Skorokhod space.} Let $S$ be a completely regular topological space whose compact sets are metrisable, and let $\mathbb F$ be a family of real continuous functions on $S$ that separates the points of $S$ and is closed under addition. By Jakubowski's criterion~\cite[Theorem~3.1]{Jak86}, a sequence of processes $Z^N$ with paths in $D([0,T],S)$ is tight as soon as (a) for every $\eta>0$ there is a compact set $K\subset S$ such that $\P(Z^N_t\in K\ \forall t\le T)\ge1-\eta$ for all $N$, and (b) for every $F\in\mathbb F$, the real processes $F(Z^N)$ are tight in $D([0,T],\R)$. For (b) we use Aldous' criterion~\cite[Theorem~1]{Ald78}: a sequence of real processes $Y^N$ with $\sup_N\E\sup_{t\le T}|Y^N_t|<\infty$ is tight in $D([0,T],\R)$ if $Y^N_{\sigma_N+\eta_N}-Y^N_{\sigma_N}\to0$ in probability for all stopping times $\sigma_N\le T$ and all constants $\eta_N\downarrow0$ (with the convention $Y^N_t=Y^N_T$ for $t\ge T$).

\paragraph{Compensators of marked point processes.} Let $(T_n,Y_n)_{n\ge1}$ be a marked point process with $T_n\uparrow\infty$, $\mathcal H_n$ the $\sigma$-field generated by an initial variable and $(T_m,Y_m)_{m\le n}$, and assume that, conditionally on $\mathcal H_n$, the next event occurs after $T_n$ with a hazard rate $\ell_n(t)$, $t>T_n$, and is of type $y$ with probability $\zeta_n(t,y)$ given that it occurs at time $t$, where $\ell_n$ and $\zeta_n$ are $\mathcal H_n$-measurable. Then, for every type $y$, the number of events of type $y$ in $[0,t]$ minus $\int_0^t\sum_n\1_{\{T_n<r\le T_{n+1}\}}\ell_n(r)\zeta_n(r,y)\,\dd r$ is a martingale in the filtration of the marked point process, whenever the compensator is integrable~\cite{Jac75}, \cite[Chapter~III]{Bre81}.

\section{The limit system}\label{sec:limit}

In the limit, a station located at $x$ with normalised area $a$ and capacity $c$ is an M/M/1/$c$ queue with service rate $a\lb f(x)$ and arrival rate $a\alpha_t(x)$. The arrival intensity $\alpha_t$ is produced by the bikes in transit: they leave the point $z$ at rate $\theta_t(z)$ and travel for a random time whose law depends on the origin and on the destination. This memory couples the station queues through a Volterra equation for the departure flux $\theta$. \Cref{sec:kernels} introduces the kernels that describe the duration of a trip, and \cref{sec:equations} states the limit system and proves that it is well posed (\cref{thm:wellposed}), by a fixed-point argument on $\theta$.

\subsection{Trip kernels}\label{sec:kernels}
The duration of a trip from $z$ to $x$ is exponential with mean $\tau(z,x)$. When the destination is drawn from the density $g$, the duration of a trip from $z$ is therefore a mixture of exponentials. The following kernels describe its density, its survival function and its hazard rate; they are the continuous counterparts of the quantities $\sigma^N_k$, $S^N_k$ and $h^N_k$ of \cref{sec:reorder}, and they enter the limit through the arrival intensity~\eqref{L3}. For $r\ge0$ and $z,x\in\W$, let
\begin{gather*}
q_r(z,x)=\frac{e^{-r/\tau(z,x)}}{\tau(z,x)},\qquad
S(z,r)=\int_\W g(y)\,e^{-r/\tau(z,y)}\,\dd y,\\
w_r(z,x)=\frac{q_r(z,x)}{S(z,r)},\qquad
h_r(z)=\frac{\int_\W g(y)\,q_r(z,y)\,\dd y}{S(z,r)} .
\end{gather*}
Here $q_r(z,\cdot)$ is the density at time $r$ of the duration of a trip from $z$ to $\cdot$, $S(z,r)$ is the probability that a trip from $z$ with destination drawn from $g$ is still running at age $r$, and $h_r(z)$ is the hazard rate of its duration. Let
\[
K_0:=\sup_{x\in\W}\int_\W\frac{\dd z}{\tau(z,x)}<\infty .
\]
Indeed, $K_0\le1/t_0$ if $t_0>0$, and $K_0\le\frac v\kappa\int_{[-\frac12,\frac12]^2}\frac{\dd z}{|z|}=4v\ln(1+\sqrt2)/\kappa$ if $\kappa>0$; this integral is finite in dimension at least two, and infinite in dimension one. Fix $\varrho_g\in(0,\frac14]$ with $\pi\varrho_g^2\|g\|_\infty\le\frac12$, and let $\tau_g=t_0+\kappa\varrho_g/v$. Since $\int_{B(z,\varrho_g)}g\le\frac12$ and $\tau(z,y)\ge\tau_g$ for $d(z,y)\ge\varrho_g$, we have $S(z,r)\ge\frac12e^{-r/\tau_g}$. Moreover, as for any mixture of exponential laws, the hazard rate $r\mapsto h_r(z)$ is nonincreasing: its derivative is minus the variance of $1/\tau(z,Y)$ when $Y$ has a density proportional to $g(y)e^{-r/\tau(z,y)}$. Hence $h_r(z)\le h_0(z)=\int_\W g(y)/\tau(z,y)\,\dd y$. We shall use repeatedly the bounds
\begin{equation}\label{eq:kernel}
\begin{gathered}
\int_0^\infty q_r(z,x)\,\dd r=1,\qquad
\sup_{r\ge0,\,x\in\W}\int_\W q_r(z,x)\,\dd z\le K_0,\\
S(z,r)\ge\tfrac12e^{-r/\tau_g},\qquad
h_r(z)\le\|g\|_\infty K_0.
\end{gathered}
\end{equation}
By symmetry of $\tau$, the second bound also holds with the integral taken in $x$.

\subsection{Equations}\label{sec:equations}
The unknowns are $u_t(x,a,c,\cdot)$, a probability vector on $\{0,\dots,c\}$ that represents the law of the number of bikes at a station located at $x$ with normalised area $a$ and capacity $c$; the departure flux density $\theta_t(z)$, namely departures plus reroutes per unit time and unit area at $z$, normalised by $N$; and the arrival intensity per unit area $\alpha_t(x)$. They solve
\begin{align}
\partial_tu_t(x,a,c,\cdot)&=u_t(x,a,c,\cdot)\,Q_c\big[a\,\alpha_t(x),\ a\,\lb f(x)\big],\tag{L1}\label{L1}\\
\theta_t(z)&=\lb f(z)\int a\,\big(1-u_t(z,a,c,0)\big)\,\Gamma_z(\dd a,\dd c)\notag\\
&\qquad+\alpha_t(z)\int a\,u_t(z,a,c,c)\,\Gamma_z(\dd a,\dd c),\tag{L2}\label{L2}\\
\alpha_t(x)&=g(x)\int_\W s_0(z)\,q_t(z,x)\,\dd z\notag\\
&\qquad+g(x)\int_0^t\!\!\int_\W\theta_r(z)\,q_{t-r}(z,x)\,\dd z\,\dd r,\tag{L3}\label{L3}
\end{align}
with $u_0$ given by \cref{ass:I}. The associated measures are defined by $\mu_t(\dd x,\dd a,\dd c,\{k\})=u_t(x,a,c,k)\,\bnu(\dd x,\dd a,\dd c)$ and
\begin{equation}\label{eq:beta}
\beta_t(\dd z,\dd r)=s_0(z)\,S(z,t)\,\dd z\,\delta_0(\dd r)+\1_{[0,t]}(r)\,\theta_r(z)\,S(z,t-r)\,\dd z\,\dd r .
\end{equation}
Since $S\,w=q$, \eqref{L3} also reads $\alpha_t(x)=g(x)\int\beta_t(\dd z,\dd r)\,w_{t-r}(z,x)$, which is the limit of the arrival intensity of \cref{prop:compensators}. The two terms of~\eqref{L2} are the departure flux and the rerouting flux at $z$.

If $f=g=1$, $\kappa=0$ and $t_0=1/\mu$, so that $\tau\equiv1/\mu$, then $\alpha_t$ does not depend on $x$, and integrating~\eqref{L3} gives $\alpha_t=\mu\,\beta_t(\W\times[0,t])=\mu\,\big(s-\int\sum_kk\,u_t\,\dd\bnu\big)$. If moreover $\bnu=\Leb\otimes\delta_1\otimes\delta_c$, \eqref{L1} is the limit equation of~\cite{FG16}.

\begin{remark}[Markovian form]\label{rem:markov}
The memory in~\eqref{L3} disappears if the bikes in transit are recorded by origin and destination. Let
\[
b_t(z,y)=g(y)\Big(s_0(z)\,e^{-t/\tau(z,y)}+\int_0^t\theta_r(z)\,e^{-(t-r)/\tau(z,y)}\,\dd r\Big)
\]
be the density of the bikes in transit from $z$ to $y$ at time $t$. Then~\eqref{L3} is equivalent to
\begin{equation}\label{eq:markov}
\partial_tb_t(z,y)=\theta_t(z)\,g(y)-\frac{b_t(z,y)}{\tau(z,y)},\qquad
\alpha_t(y)=\int_\W\frac{b_t(z,y)}{\tau(z,y)}\,\dd z,
\end{equation}
with $b_0(z,y)=s_0(z)g(y)$, and \eqref{L1}, \eqref{L2} and~\eqref{eq:markov} form an autonomous system for $(u_t,b_t)$, without memory, which conserves the fleet: the sum of $\int\sum_kk\,u_t\,\dd\bnu$ and of $\iint b_t$ is constant. It corresponds to the original construction of \cref{sec:dynamics}, in which the destination of a bike is known during its trip. We prove \cref{thm:main} with the measure $\beta^N$, which does not record the destinations, because the arrival rates of the reordered construction of \cref{sec:reorder} are functionals of $(\mu^N,\beta^N)$; the form~\eqref{eq:markov} is convenient to define the stationary points (\cref{sec:stationary}).
\end{remark}

\begin{theorem}[Well-posedness]\label{thm:wellposed}
Let $T>0$. The system \eqref{L1}--\eqref{L3} has a unique solution $(u,\theta,\alpha)$ on $[0,T]$ such that $\theta$ and $\alpha$ are bounded and measurable on $[0,T]\times\W$. It satisfies $0\le\theta_t(z)\le C_1e^{C_2t}$, with $C_1=\lb\|f\|_\infty+\|g\|_\infty K_0\|s_0\|_\infty$ and $C_2=\|g\|_\infty K_0$, and it conserves the fleet:
\begin{equation}\label{eq:conservation}
\int\sum_{k}k\,u_t(x,a,c,k)\,\bnu(\dd x,\dd a,\dd c)+\beta_t(\W\times[0,t])=s\qquad\text{for all }t\in[0,T].
\end{equation}
\end{theorem}

\begin{lemma}[Sensitivity of the M/M/1/$c$ queue]\label{lem:mm1c}
Let $u^1,u^2$ solve $\partial_tu^i=u^iQ_c[\alpha^i_t,\lambda]$ with the same initial condition, where $\alpha^1,\alpha^2\ge0$ are locally integrable. Then $\|u^1_t-u^2_t\|_{1}\le2\int_0^t|\alpha^1_r-\alpha^2_r|\,\dd r$.
\end{lemma}
\begin{proof}
Let $P^1_{r,t}$ be the propagator of $Q_c[\alpha^1_\cdot,\lambda]$. It is a Markov kernel, hence a contraction for the $\ell^1$ norm of signed row vectors. Duhamel's formula gives
\[
u^1_t-u^2_t=\int_0^tu^2_r\,\big(Q_c[\alpha^1_r,\lambda]-Q_c[\alpha^2_r,\lambda]\big)\,P^1_{r,t}\,\dd r,
\]
and $\|u\,(Q_c[\alpha,\lambda]-Q_c[\alpha',\lambda])\|_1\le2|\alpha-\alpha'|$ for every probability vector $u$.
\end{proof}

\begin{proof}[Proof of \cref{thm:wellposed}]
\emph{A priori bound.} Let $(u,\theta,\alpha)$ be a solution with $\theta$ and $\alpha$ bounded. Since $\int a\,\Gamma_z(\dd a,\dd c)=1$ for almost every $z$ (\cref{lem:area}), \eqref{L2} gives $0\le\theta_t\le\lb\|f\|_\infty+\alpha_t$, and~\eqref{L3} together with~\eqref{eq:kernel} gives
\[
\|\alpha_t\|_\infty\le\|g\|_\infty K_0\Big(\|s_0\|_\infty+\int_0^t\|\theta_r\|_\infty\dd r\Big).
\]
Hence $\|\theta_t\|_\infty\le C_1+C_2\int_0^t\|\theta_r\|_\infty\dd r$, and Gronwall's lemma yields $\|\theta_t\|_\infty\le C_1e^{C_2t}$.

\emph{Fixed-point map.} Let $\mathcal B$ be the set of measurable functions $\theta$ on $[0,T]\times\W$ with $0\le\theta_t\le C_1e^{C_2t}$. For $\theta\in\mathcal B$, define $\alpha^\theta$ by~\eqref{L3}, which is bounded by the estimate above; then $u^\theta$ by~\eqref{L1}, a linear differential equation with bounded coefficients for each $(x,a,c)$, whose solution is measurable in $(x,a,c)$; and $\Phi(\theta)$ by the right-hand side of~\eqref{L2}. The computation of the previous step shows that $\Phi(\mathcal B)\subset\mathcal B$. For $\theta,\theta'\in\mathcal B$, write $\Delta\alpha=\alpha^\theta-\alpha^{\theta'}$ and similarly $\Delta u$. Then:
\begin{itemize}[leftmargin=2em]
\item by~\eqref{L3} and~\eqref{eq:kernel}, $\|\Delta\alpha_t\|_\infty\le C_2\int_0^t\|\theta_r-\theta'_r\|_\infty\dd r$;
\item by \cref{lem:mm1c}, applied with the arrival rates $a\alpha_t(x)$,
\[\|\Delta u_t(x,a,c,\cdot)\|_1\le2a\int_0^t|\Delta\alpha_r(x)|\,\dd r ;\]
\item by~\eqref{L2}, with $R=C_1e^{C_2T}$ a bound on $\alpha^{\theta'}$,
\begin{align*}
|\Phi(\theta)_t-\Phi(\theta')_t|(z)&\le|\Delta\alpha_t(z)|\\
&\qquad+(\lb\|f\|_\infty+R)\int a\,\|\Delta u_t(z,a,c,\cdot)\|_1\Gamma_z(\dd a,\dd c)\\
&\le|\Delta\alpha_t(z)|+2\bar m_2(\lb\|f\|_\infty+R)\int_0^t|\Delta\alpha_r(z)|\dd r .
\end{align*}
\end{itemize}
Combining the three bounds, $\|\Phi(\theta)_t-\Phi(\theta')_t\|_\infty\le L\int_0^t\|\theta_r-\theta'_r\|_\infty\dd r$ with $L=C_2\big(1+2\bar m_2T(\lb\|f\|_\infty+R)\big)$. The Picard iterates $\theta^{k+1}=\Phi(\theta^k)$ therefore converge uniformly on $[0,T]\times\W$, since $\sup_{r\le t}\|\theta^{k+1}_r-\theta^k_r\|_\infty\le R(Lt)^k/k!$, to a fixed point; two fixed points coincide by Gronwall's lemma. By the a priori bound, every bounded solution lies in $\mathcal B$, which gives uniqueness among bounded solutions.

\emph{Conservation.} By~\eqref{L1},
\begin{multline*}
\frac{\dd}{\dd t}\int\sum_kk\,u_t\,\dd\bnu\\
=\int\big[a\alpha_t(x)\big(1-u_t(x,a,c,c)\big)-a\lb f(x)\big(1-u_t(x,a,c,0)\big)\big]\,\bnu(\dd x,\dd a,\dd c).
\end{multline*}
By~\eqref{eq:beta}, $\frac{\dd}{\dd t}\beta_t(\W\times[0,t])=\int\theta_t-\int\beta_t(\dd z,\dd r)\,h_{t-r}(z)$. By~\eqref{L2}, $\int\theta_t$ is the departure term plus $\int a\alpha_t(x)u_t(x,a,c,c)\,\bnu(\dd x,\dd a,\dd c)$. By Fubini's theorem, the last term equals the total arrival flux
\[
\int\beta_t(\dd z,\dd r)\int g(y)\,w_{t-r}(z,y)\,\dd y=\int_\W\alpha_t(y)\,\dd y=\int a\,\alpha_t(x)\,\bnu(\dd x,\dd a,\dd c),
\]
by \cref{lem:area}. The two derivatives therefore cancel, and the value at $t=0$ is $s$ by \cref{ass:I}.
\end{proof}

\section{Destinations drawn at arrival}\label{sec:reorder}

In the model of \cref{sec:dynamics}, the destination $J$ of a leg is drawn when the leg is created, and its duration $\tau_{kJ}\mathcal E$ depends on $J$. We construct a process with the same law in which the order of sampling is reversed: the duration is drawn at creation from its marginal law, and the destination at the end of the leg from its conditional law given the duration. In this construction the destinations of the bikes in transit are not yet drawn, and the arrival rates are functionals of the empirical measures.

\paragraph{Law of the mark of a leg.} Fix an origin $k$. The mark $(J,D)$ of a leg created at $k$, made of its destination and its duration, has law
\begin{equation}\label{eq:mark}
\nu^N_k(\{j\}\times\dd r)=p_{kj}\,q_r(x_k,x_j)\,\dd r,\qquad j\neq k,\ r>0,
\end{equation}
since $J$ has law $p_{k\cdot}$ and, given $J=j$, $D=\tau_{kj}\mathcal E$ has density $q_r(x_k,x_j)$. The duration $D$ therefore has density, survival function and hazard rate
\[
\sigma^N_k(r)=\sum_{j\neq k}p_{kj}\,q_r(x_k,x_j),\qquad
S^N_k(r)=\sum_{j\neq k}p_{kj}\,e^{-r/\tau_{kj}},
\]
and $h^N_k(r)=\sigma^N_k(r)/S^N_k(r)$,
and, given $D=r$, the destination is $j$ with probability
\[
\varpi^N_k(j\,|\,r)=\frac{p_{kj}\,q_r(x_k,x_j)}{\sigma^N_k(r)} .
\]
For fixed $N$, $h^N_k(r)\le\max_{j\neq k}1/\tau_{kj}<\infty$, since the stations are distinct.

\paragraph{Reordered construction.} The dynamics are those of \cref{sec:dynamics}, except for the way legs are sampled. A leg created at station $k$ at time $u$
\begin{enumerate}[label=(\alph*),leftmargin=2.5em]
\item receives at creation a duration $D$ with density $\sigma^N_k$, independent of everything else;
\item at time $u+D$, receives a destination $J$ drawn from $\varpi^N_k(\cdot\,|\,D)$, independent of everything else; the bike then docks at $J$ if $X_J<c_J$, and is rerouted from $J$ otherwise.
\end{enumerate}

\begin{lemma}[Same law]\label{lem:samelaw}
The original and the reordered constructions define processes $\big(X(t),\{(k_b,u_b)\}_{b\in\cL(t)}\big)_{t\ge0}$ with the same law, jointly with the times and stations of the ends of the legs. In particular, $(\mu^N,\beta^N)$ has the same law under both constructions.
\end{lemma}

\begin{proof}
In both constructions, the system is driven by the user clocks, a family $\Pi$ of independent Poisson processes, and by the marks $(J_b,D_b)$ of the legs, indexed by their order of creation. The path on $[0,T]$ is the same measurable function of $\big(\Pi,(J_b,D_b)_{b\ge1}\big)$ in both cases. Indeed, $J_b$ is used only at time $u_b+D_b$; the origin $k_b$ and the creation time $u_b$ of leg $b$ are functions of $\Pi$ and of $(J_{b'},D_{b'})_{b'<b}$; only finitely many events occur on $[0,T]$, since the total jump rate is bounded at fixed $N$; and almost surely no two events occur at the same time, since the durations have densities and the user clocks are independent Poisson processes. The events can therefore be processed one at a time, in chronological order. Moreover, in both constructions, conditionally on $\big(\Pi,(J_{b'},D_{b'})_{b'<b}\big)$, the mark $(J_b,D_b)$ has law $\nu^N_{k_b}$: in the original construction by~\eqref{eq:mark}, in the reordered one by definition of $\sigma^N_k$ and $\varpi^N_k$. By induction on $m$, the laws of $\big(\Pi,(J_b,D_b)_{b\le m}\big)$ coincide in the two constructions for every $m$, hence so do the laws of $\big(\Pi,(J_b,D_b)_{b\ge1}\big)$ and of the paths.
\end{proof}

From now on we work with the reordered construction. Let $\cG$ be the natural filtration of the process
\[
Z(t)=\big(X(t),\{(k_b,u_b)\}_{b\in\cL(t)}\big).
\] The jumps of $Z$ reveal the departures (time and station) and the ends of legs (time, leg and station), but not the durations of the legs in transit.

\begin{proposition}[Intensities]\label{prop:compensators}
Let $\mathcal D_k(t)$ be the number of departures from station $k$ in $[0,t]$, and let $\mathcal A_{b,j}(t)$ be the indicator that leg $b$ has ended at station $j$ by time $t$. Then
\[
\mathcal D_k(t)-\int_0^t\lb\varphi_k\1_{\{X_k(r)>0\}}\,\dd r,\qquad
\mathcal A_{b,j}(t)-\int_0^t\1_{\{b\in\cL(r)\}}\,\frac{p_{k_bj}\,q_{r-u_b}(x_{k_b},x_j)}{S^N_{k_b}(r-u_b)}\,\dd r
\]
are $\cG$-martingales. Consequently, the intensity of arrivals at station $j$ (docked or rerouted) is $\psi_j\,A^N_j(t)$, and the intensity of the end of leg $b$ is $h^N_{k_b}(t-u_b)$, where
\[
A^N_j(t)=\frac1N\sum_{b\in\cL(t),\,k_b\neq j}w^N_{t-u_b}(k_b,j),\qquad
w^N_r(k,j)=\frac{q_r(x_k,x_j)}{(1-\gamma_k)\,S^N_k(r)} .
\]
\end{proposition}

\begin{proof}
Let $T_1<T_2<\cdots$ be the successive jump times of $Z$, namely the departures and the ends of legs; arrivals of users at empty stations change nothing and are ignored. Let $Y_n$ be the type of the $n$-th event (a departure from $k$, or the end of leg $b$ at station $j$), and $\mathcal H_n=\sigma\big(Z(0),(T_m,Y_m)_{m\le n}\big)$. The filtration $\cG$ is that of the marked point process $(T_n,Y_n)_n$ started from $Z(0)$, and $Z(T_n)$ is $\mathcal H_n$-measurable.

\emph{Step 1: competing clocks.} We show by induction on $n$ that, conditionally on $\mathcal H_n$:
\begin{enumerate}[label=(\roman*),leftmargin=2.5em]
\item the user clocks after $T_n$ are independent Poisson processes with rates $\lb\varphi_k$;
\item the residual durations $D_b-(T_n-u_b)$ of the legs $b\in\cL(T_n)$ are independent of each other and of~(i), with survival functions $r\mapsto S^N_{k_b}(T_n-u_b+r)/S^N_{k_b}(T_n-u_b)$;
\item the destination of each such leg will be drawn at its end from $\varpi^N_{k_b}(\cdot\,|\,D_b)$, independently of everything else.
\end{enumerate}
For $n=0$ (with $T_0=0$), this is the construction: the legs present at time $0$ are created at time $0$ with fresh marks. Assume that it holds for $n$. The $(n+1)$-th event is the first ring among the independent clocks (i) and (ii), restricted to the user clocks of non-empty stations. If it is the ring of the user clock of a non-empty station $k$, the type $Y_{n+1}$ is a departure from $k$. If it is the end of a leg $b$, its destination $j$ is drawn from $\varpi^N_{k_b}(\cdot\,|\,T_{n+1}-u_b)$ by (iii), independently of the other clocks, and $Y_{n+1}$ records $b$ and $j$; the bike docks at $j$ if $X_j(T_n)<c_j$ and is rerouted otherwise, which is determined by $Z(T_n)$ and $j$. In both cases, $Y_{n+1}$ is a function of the clock that rings first and of an independent draw. Conditioning in addition on its time $T_{n+1}$ and on its type, the other clocks remain independent, each conditioned to exceed $T_{n+1}$. For the user clocks this changes nothing, by the lack of memory of Poisson processes. For a leg $b$, conditioning $D_b-(T_n-u_b)$ to exceed $T_{n+1}-T_n$ gives the survival function $S^N_{k_b}(T_{n+1}-u_b+\cdot)/S^N_{k_b}(T_{n+1}-u_b)$. A leg created at $T_{n+1}$, by a departure or a reroute, receives a fresh duration with density $\sigma^N_k$, independent of everything else, and destinations are drawn independently at the end of each leg. Hence (i)--(iii) hold for $n+1$.

\emph{Step 2: compensators.} By Step~1, conditionally on $\mathcal H_n$ and for $t>T_n$, the next event has hazard rate
\[
\sum_k\lb\varphi_k\1_{\{X_k(T_n)>0\}}+\sum_{b\in\cL(T_n)}h^N_{k_b}(t-u_b),
\]
and, given that it occurs at time $t$, it is a departure from $k$ with probability proportional to $\lb\varphi_k\1_{\{X_k(T_n)>0\}}$, or the end of leg $b$ at station $j$ with probability proportional to $h^N_{k_b}(t-u_b)\,\varpi^N_{k_b}(j\,|\,t-u_b)=p_{k_bj}q_{t-u_b}(x_{k_b},x_j)/S^N_{k_b}(t-u_b)$. At fixed $N$ the total hazard is at most $\lb N+M\max_{k\neq j}\tau_{kj}^{-1}$, so that $T_n\to\infty$ and the compensators are integrable on $[0,T]$. The result on compensators of marked point processes recalled in \cref{sec:literature} gives the two martingales, since $Z$ is constant on $[T_n,T_{n+1})$. The expressions of the intensities follow from $p_{kj}=\psi_j/(N(1-\gamma_k))$ and by summing over $j$ or over $b$.
\end{proof}

As in~\cite{FG16}, the destination of a bike is drawn at the end of its trip, but from a law that depends on the origin and on the duration of the trip, and the durations are mixtures of exponentials. This is why the legs carry their creation time, and why the hazard $h^N_k$ depends on their age. Since $A^N_j$ is the integral of the deterministic kernel $w^N(\cdot,j)$ against $\beta^N_t$, the arrival rate at a station is a functional of the empirical measures. When $\tau\equiv1/\mu$, we have $h^N_k\equiv\mu$ and $\varpi^N_k(j\,|\,r)=p_{kj}$, and the reordered construction is that of~\cite{FG16}.

\section{A priori estimates}\label{sec:estimates}

The proof of \cref{thm:main} needs three estimates that are uniform in $N$. \Cref{lem:geom} replaces sums over the stations by integrals, uniformly, using only $\eps_N\to0$. \Cref{lem:legs} bounds the number of legs, which could a priori be inflated by cascades of reroutes; together with Doob's inequality, it makes the martingale terms vanish in the limit. \Cref{lem:near} controls the singularity of the trip rate near the diagonal: when $t_0=0$, a trip between two nearby stations ends at a rate of order $v/(\kappa d)$, which is unbounded, but this contribution is small after integration in time. These estimates are used in \cref{sec:proof} for tightness, through Aldous' criterion, and for the identification of the limit points.

Throughout this section, $\chi(u)=\min\{1,(u-1)^+\}$ and $\chi_\delta(u)=\chi(u/\delta)$ for $\delta>0$: the function $\chi_\delta:\R_+\to[0,1]$ is Lipschitz, with $\chi_\delta=0$ on $[0,\delta]$ and $\chi_\delta=1$ on $[2\delta,\infty)$, and $\chi_\delta(u)$ increases to $\1_{\{u>0\}}$ as $\delta$ decreases to $0$. We write $d_{kj}=d(x_k,x_j)$.

\begin{lemma}[Deterministic geometry]\label{lem:geom}
Under (G2), for $N$ large enough:
\begin{enumerate}[label=(\roman*)]
\item $\max_k\gamma_k\le\pi\|g\|_\infty\eps_N^2$, and, for all $k$,
\[
|\varphi_k-a_kf(x_k)|\le a_k\,\omega_f(\eps_N),\qquad |\psi_k-a_kg(x_k)|\le a_k\,\omega_g(\eps_N);
\]
\item for every $\delta>0$, $\max_k\sum_{j\ne k:\,d_{kj}<\delta}p_{kj}\le2\pi\|g\|_\infty(\delta+\eps_N)^2$;
\item $\sup_{k\le N,\,r\ge0}\big|S^N_k(r)-S(x_k,r)\big|\to0$; in particular $S^N_k(r)\ge\frac12S_T$ for $r\le T$, where $S_T:=\frac12e^{-T/\tau_g}$;
\item for every $\delta>0$,
\[
\sup_{k\le N,\,r\le T}\Big|\sum_{j\neq k}p_{kj}\,\chi_\delta(d_{kj})\,q_r(x_k,x_j)-\int_\W g(y)\,\chi_\delta(d(x_k,y))\,q_r(x_k,y)\,\dd y\Big|\to0 .
\]
\end{enumerate}
\end{lemma}

\begin{proof}
(i) The cell $C_k$ lies in a disc of radius $\eps_N$, so $\gamma_k=\int_{C_k}g\le\pi\eps_N^2\|g\|_\infty$; the bounds on $\varphi_k$ and $\psi_k$ follow from $|f(y)-f(x_k)|\le\omega_f(\eps_N)$ for $y\in C_k$, and similarly for $g$. (ii) The cells of the stations at distance less than $\delta$ from $x_k$ lie in $B(x_k,\delta+\eps_N)$, and $1/(1-\gamma_k)\le2$ for $N$ large, by (i) and (G2). (iii) and (iv) For a bounded function $F$ on $\W$, $\sum_j\gamma_jF(x_j)-\int gF=\sum_j\int_{C_j}g(y)\big(F(x_j)-F(y)\big)\dd y$, and removing the term $j=k$ and renormalising costs at most $2\gamma_k\|F\|_\infty$. For $F(y)=e^{-r/\tau(x_k,y)}$ and $\varrho=d(x_k,y)$, we have $|\partial_\varrho F|=\frac{\kappa}{v}\frac{r}{\tau^2}e^{-r/\tau}\le\frac{\kappa}{v}\frac{1}{e\,\tau}\le\frac1{e\varrho}$, uniformly in $r$. Hence $|F(x_j)-F(y)|\le 2\eps_N/(e\varrho)$ when $y\in C_j$ and $\varrho\ge2\eps_N$, and $|F(x_j)-F(y)|\le1$ otherwise. The error is therefore at most
\[
\|g\|_\infty\Big(4\pi\eps_N^2+\frac{2\eps_N}{e}\int_{\{\varrho\ge2\eps_N\}}\frac{\dd y}{\varrho}\Big)+2\gamma_k=O(\eps_N),
\]
uniformly in $k$ and $r$, since $\int_\W\dd y/d(x_k,y)=4\ln(1+\sqrt2)$ does not depend on $k$. The lower bound in (iii) follows from~\eqref{eq:kernel}. For (iv), the function $y\mapsto\chi_\delta(d(x_k,y))\,q_r(x_k,y)$ is Lipschitz with a constant that depends only on $\delta$ and $T$, since $\tau\ge t_0+\kappa\delta/v>0$ on its support, and the same decomposition applies.
\end{proof}

\begin{lemma}[Number of legs]\label{lem:legs}
Let $\mathfrak L^N(T)$ be the number of legs created in $[0,T]$, including those present at time $0$. Then $\E\,\mathfrak L^N(T)\le C N$, and $|\cL(t)|\le M$ for all $t$.
\end{lemma}

\begin{proof}
A \emph{journey} is a maximal sequence of legs linked by reroutes. It starts either at time $0$ or at a departure, so the number of journeys is at most $M+\mathcal D(T)$, where $\mathcal D(T)$ is the total number of departures and $\E\mathcal D(T)\le\lb NT$. By \cref{lem:samelaw}, we may argue in the original construction. Choose $r_*>0$ with $2\pi\|g\|_\infty(r_*+\eps_N)^2\le\frac12$ for $N$ large, and let $t_*=t_0+\kappa r_*/v>0$. By \cref{lem:geom}(ii), each new leg, conditionally on the past at its creation, has duration $\tau_{kJ}\mathcal E\ge t_*$ with probability at least $q_*:=\frac12e^{-1}$, since this holds when $d(x_k,x_J)\ge r_*$ and $\mathcal E\ge1$. At most $T/t_*+2$ legs of duration at least $t_*$ of a given journey start in $[0,T]$. Therefore, conditionally on the past at the start of a journey, the number of its legs created in $[0,T]$ is stochastically dominated by a negative binomial variable with mean $(T/t_*+2)/q_*$. Since each journey starts at a stopping time, summing over the journeys gives $\E\,\mathfrak L^N(T)\le(M+\lb NT)(T/t_*+2)/q_*\le CN$.
\end{proof}

Let $R^N(r)=\frac1N\sum_{b\in\cL(r)}h^N_{k_b}(r-u_b)=\frac1N\sum_j\psi_jA^N_j(r)$ be the total intensity of the ends of legs, divided by $N$, and split it according to the distance of the destination:
\[
R^{N,\delta}_{\rm near}(r)=\frac1N\sum_{b\in\cL(r)}\frac{\sum_{j\neq k_b}p_{k_bj}\big(1-\chi_\delta(d_{k_bj})\big)\,q_{r-u_b}(x_{k_b},x_j)}{S^N_{k_b}(r-u_b)}
\]
and $R^{N,\delta}_{\rm far}=R^N-R^{N,\delta}_{\rm near}$.

\begin{lemma}[Integrating out the diagonal singularity]\label{lem:near}
For $N$ large and every $\delta\in(0,1)$,
\[
\E\int_0^TR^{N,\delta}_{\rm near}(r)\,\dd r\le C(\delta+\eps_N)^2,\qquad
\sup_{r\le T}R^{N,\delta}_{\rm far}(r)\le\frac{2M}{N\,(t_0+\kappa\delta/v)\,S_T},
\]
and $\E\int_0^TR^N(r)\,\dd r\le C$.
\end{lemma}

\begin{proof}
By~\eqref{eq:kernel} and \cref{lem:geom}(ii)--(iii), each leg $b$ contributes to the time integral of the near part at most
\[
\frac{2}{S_T}\sum_{j:\,d_{k_bj}<2\delta}p_{k_bj}\int_{u_b}^\infty q_{r-u_b}(x_{k_b},x_j)\,\dd r\le\frac{4\pi\|g\|_\infty}{S_T}(2\delta+\eps_N)^2 .
\]
Summing over the $\mathfrak L^N(T)$ legs and using \cref{lem:legs} gives the first bound. On the support of $\chi_\delta$, $q_r\le1/\tau\le1/(t_0+\kappa\delta/v)$, and there are at most $M$ legs in transit, which gives the second bound. The third bound holds because $N\int_0^TR^N(r)\,\dd r$ is the compensator of the number of ends of legs in $[0,T]$, whose expectation is at most $\E\,\mathfrak L^N(T)$.
\end{proof}

These estimates are the only place where the singularity of $1/\tau$ at distance zero, when $t_0=0$, matters. A leg to a very close station has a large instantaneous rate but ends quickly, and $\int_0^\infty q_r\,\dd r=1$: after integration in time, short trips weigh no more than any other trip, and they are rare by \cref{lem:geom}(ii). When $t_0>0$, $q_r\le1/t_0$ and \cref{lem:near} is immediate.

\section{Proof of the mean-field limit}\label{sec:proof}

\mainthm*

The proof follows the classical route of~\cite[Chapter~1]{Moh25}. We write the evolution equations of $(\mu^N,\beta^N)$ with their martingale terms (\cref{sec:evolution}), prove tightness in $\mathbb D_T$ (\cref{sec:tightness}), show that every limit point is a weak solution of the limit system (\cref{sec:identification}), and prove that weak solutions are unique (\cref{sec:uniqueness}).

\subsection{Evolution equations}\label{sec:evolution}
For a function $F$ on $E$ and a station $j$, we write $F_j(r)$ for $F(x_j,a_j,c_j,X_j(r))$, and define $\nabla^\pm F_j(r)$ in the same way. By \cref{prop:compensators}, for $F\in C_b(E)$ and $G\in C(\W\times[0,T])$, we have
\begin{align}
\ip{\mu^N_t}{F}&=\ip{\mu^N_0}{F}+\int_0^t\frac1N\sum_{j=1}^N\Big[\lb\varphi_j\1_{\{X_j>0\}}\nabla^-F_j\notag\\
&\qquad\qquad+\psi_jA^N_j(r)\1_{\{X_j<c_j\}}\nabla^+F_j\Big]\dd r+\mathcal M^{N,F}_t,\label{eq:muN}\\
\ip{\beta^N_t}{G}&=\ip{\beta^N_0}{G}+\int_0^t\frac1N\sum_{j=1}^N\Big[\lb\varphi_j\1_{\{X_j>0\}}+\psi_jA^N_j(r)\1_{\{X_j=c_j\}}\Big]G(x_j,r)\,\dd r\notag\\
&\qquad-\int_0^t\frac1N\sum_{b\in\cL(r)}h^N_{k_b}(r-u_b)\,G(x_{k_b},u_b)\,\dd r+\mathcal M^{N,G}_t,\label{eq:betaN}
\end{align}
where $\mathcal M^{N,F}$ and $\mathcal M^{N,G}$ are $\cG$-martingales. The jumps of $\ip{\mu^N}{F}$ and $\ip{\beta^N}{G}$ are bounded by $2\|F\|_\infty/N$ and $2\|G\|_\infty/N$, and the total intensity of jumps is at most $N(\lb+R^N(r))$, since $\frac1N\sum_j\varphi_j=1$. Hence, by Doob's inequality and \cref{lem:near},
\begin{equation}\label{eq:mart}
\E\sup_{t\le T}|\mathcal M^{N,F}_t|^2\le\frac{16\|F\|_\infty^2}{N}\,\E\int_0^T\big(\lb+R^N(r)\big)\,\dd r\le\frac{C\|F\|^2_\infty}{N},
\end{equation}
and similarly for $\mathcal M^{N,G}$.

\subsection{Tightness}\label{sec:tightness}
We apply the criteria recalled in \cref{sec:literature} with $S=\mathcal M_F(E)\times\mathcal M_F(\W\times[0,T])$, a Polish space.

\emph{Compact containment.} The marginal of $\mu^N_t$ on $\mathsf Y$ is $\nu^N$ for all $t$, and $\{\nu^N\}_N\cup\{\bnu\}$ is compact by (G1). Since the number of bikes at a station takes at most $C+1$ values, the probability measures on $E$ whose marginal on $\mathsf Y$ lies in a compact set form a compact set. The measures $\beta^N_t$ have mass at most $M/N\le2s$ for $N$ large and are carried by the compact set $\W\times[0,T]$.

\emph{Real-valued projections.} Let $F\in C_b(E)$ and $G\in C(\W\times[0,T])$. For a stopping time $\sigma\le T$ and $\eta\in(0,1)$, by~\eqref{eq:muN}, \cref{lem:near} with $\delta=\eta^{1/3}$, and~\eqref{eq:mart},
\begin{align*}
\E\big|\ip{\mu^N_{\sigma+\eta}}{F}-\ip{\mu^N_\sigma}{F}\big|
&\le2\|F\|_\infty\,\E\int_\sigma^{\sigma+\eta}\big(\lb+R^{N,\delta}_{\rm far}(r)+R^{N,\delta}_{\rm near}(r)\big)\,\dd r\\
&\qquad+\E\big|\mathcal M^{N,F}_{\sigma+\eta}-\mathcal M^{N,F}_\sigma\big|\\
&\le C\Big(\eta+\eta^{2/3}+(\eta^{1/3}+\eps_N)^2+N^{-1/2}\Big),
\end{align*}
and the same bound holds for $G$. Let $\mathbb F_E$ be the set of finite linear combinations, with rational coefficients, of the constant function $1$ and of the functions $\phi(x,a)\1_{\{c=c',\,k=\ell\}}$, where $1\le c'\le C$, $0\le\ell\le c'$ and $\phi$ runs over a countable dense subset of the space of continuous functions with compact support on $\W\times(0,\infty)$; let $\mathbb F_T$ be the set of finite rational linear combinations of the elements of a countable dense subset of $C(\W\times[0,T])$. The family $\mathbb F$ of the functions $(m,m')\mapsto\ip mF+\ip{m'}G$, with $F\in\mathbb F_E$ and $G\in\mathbb F_T$, consists of continuous functions, is closed under addition, and separates the points of $S$: two finite measures on $E$ that agree on $1$ and on every $\phi\1_{\{c=c',\,k=\ell\}}$ are equal. By the bound above, Aldous' criterion holds for every element of $\mathbb F$, and Jakubowski's criterion shows that $(\mu^N,\beta^N)$ is tight in $\mathbb D_T$. Since the jumps are $O(1/N)$, every limit point has continuous paths.

\subsection{Identification of the limit points}\label{sec:identification}
Let $(\mu,\beta)$ be a limit point. By Skorokhod's representation theorem, we may assume that $(\mu^N,\beta^N)\to(\mu,\beta)$ almost surely, uniformly on $[0,T]$, along a subsequence. We show that, almost surely, $(\mu,\beta)$ satisfies the following conditions, which define a \emph{weak solution}:
\begin{enumerate}[label=(W\arabic*),leftmargin=3em]
\item the marginal of $\mu_t$ on $\mathsf Y$ is $\bnu$ for all $t$; $\beta_t$ is carried by $\W\times[0,t]$; $\mu_0$ and $\beta_0$ are as in \cref{ass:I};
\item with $\bar\alpha_r(x):=g(x)\int\beta_r(\dd z,\dd u)\,w_{r-u}(z,x)\in[0,\infty]$,
\[
\int_0^T\!\!\int a\,\bar\alpha_r(x)\,\mu_r(\dd x,\dd a,\dd c,\dd k)\,\dd r<\infty ;
\]
\item for all $F\in C_b(E)$, $G\in C(\W\times[0,T])$ and $t\le T$,
\begin{align*}
\ip{\mu_t}{F}&=\ip{\mu_0}{F}+\int_0^t\!\!\int\Big[\lb af(x)\1_{\{k>0\}}\nabla^-F+a\bar\alpha_r(x)\1_{\{k<c\}}\nabla^+F\Big]\dd\mu_r\,\dd r,\\
\ip{\beta_t}{G}&=\ip{\beta_0}{G}+\int_0^t\!\!\int\Big[\lb af(x)\1_{\{k>0\}}+a\bar\alpha_r(x)\1_{\{k=c\}}\Big]G(x,r)\,\dd\mu_r\,\dd r\\
&\qquad-\int_0^t\!\!\int h_{r-u}(z)\,G(z,u)\,\beta_r(\dd z,\dd u)\,\dd r .
\end{align*}
\end{enumerate}

Condition (W1) is immediate. For (W2) and (W3), consider the terms of~\eqref{eq:muN}. The martingale term vanishes in the limit by~\eqref{eq:mart}.

\emph{Departure term.} By \cref{lem:geom}(i),
\[
\frac1N\sum_j\lb\varphi_j\1_{\{X_j>0\}}\nabla^-F_j=\ip{\mu^N_r}{\lb af\1_{\{k>0\}}\nabla^-F}+O(\omega_f(\eps_N)).
\]
The integrand is continuous but unbounded in $a$. By (G1),
\[
\sup_N\frac1N\sum_ja_j\1_{\{a_j>\bar a\}}\le\frac1{\bar a}\,\sup_N\frac1N\sum_ja_j^2\xrightarrow[\bar a\to\infty]{}0,
\]
so we may replace $a$ by $a\wedge\bar a$ at a cost uniform in $N$, and pass to the limit.

\emph{Arrival term, far part.} Split $A^N_j=A^{N,\delta}_{j,\rm far}+A^{N,\delta}_{j,\rm near}$ by inserting $\chi_\delta(d_{k_bj})$ and $1-\chi_\delta(d_{k_bj})$ in the sum that defines $A^N_j$. By \cref{lem:geom}(i) and (iii), $\sup_{r\le T}|w^N_r(k,j)-w_r(x_k,x_j)|\,\chi_\delta(d_{kj})\to0$ uniformly in $k,j$, and $w_r\chi_\delta\le2/((t_0+\kappa\delta/v)S_T)$. Replacing also $\psi_j$ by $a_jg(x_j)$, at a cost $O(\omega_g(\eps_N))$, we get, uniformly in $r\le T$,
\begin{multline*}
\frac1N\sum_j\psi_jA^{N,\delta}_{j,\rm far}(r)\1_{\{X_j<c_j\}}\nabla^+F_j
=\iint a\,g(x)\1_{\{k<c\}}\nabla^+F(x,a,c,k)\\
\times w_{r-u}(z,x)\,\chi_\delta(d(z,x))\;\mu^N_r(\dd x,\dd a,\dd c,\dd k)\,\beta^N_r(\dd z,\dd u)+o(1).
\end{multline*}
After truncation of $a$, the integrand is continuous and bounded on the support of $\mu^N_r\otimes\beta^N_r$, which is carried by $\{u\le r\}$. Since $\mu^N_r\otimes\beta^N_r\to\mu_r\otimes\beta_r$ weakly, this converges to the same expression with $(\mu_r,\beta_r)$.

\emph{Arrival term, near part.} By \cref{lem:near}, the time integral of $\frac1N\sum_j\psi_jA^{N,\delta}_{j,\rm near}$ is $O((\delta+\eps_N)^2)$ in $L^1(\P)$, uniformly in $N$.

\emph{Removing the cut-off.} By Fatou's lemma and \cref{lem:near},
\[
\E\int_0^T\!\!\iint a\,g(x)\,w_{r-u}(z,x)\,\chi_\delta(d(z,x))\,\dd\mu_r\,\dd\beta_r\,\dd r\le C\qquad\text{uniformly in }\delta.
\]
As $\delta\downarrow0$, $\chi_\delta(d(z,x))\uparrow\1_{\{z\neq x\}}$, and the diagonal $\{z=x\}$ is $\mu_r\otimes\beta_r$-negligible because the $x$-marginal of $\mu_r$ has the density $\ell$, by (G3). Monotone convergence gives (W2) almost surely, and dominated convergence then turns the far part into the arrival term of (W3).

\emph{Equation for $\beta$.} The dispatch term of~\eqref{eq:betaN} is treated in the same way. For the removal term, split $h^N_k(r)$ with $\chi_\delta$. The far part converges to $h^\delta_r(z)=\int g(y)\chi_\delta(d(z,y))q_r(z,y)\,\dd y/S(z,r)$, uniformly for $r\le T$, by \cref{lem:geom}(iii) and (iv), and $h^\delta$ is bounded and continuous. The near part is controlled by \cref{lem:near}. Finally $h^\delta\uparrow h$, which is bounded on $[0,T]\times\W$ by~\eqref{eq:kernel}.

\subsection{Uniqueness of weak solutions and conclusion}\label{sec:uniqueness}

\begin{lemma}[Weak solutions]\label{lem:weak}
Every pair $(\mu,\beta)$ satisfying (W1)--(W3) is of the form $\mu_t(\dd x,\dd a,\dd c,\{k\})=u_t(x,a,c,k)\,\bnu(\dd x,\dd a,\dd c)$, with $\beta_t$ given by~\eqref{eq:beta}, where $(u,\theta,\alpha)$ is the bounded solution of~\eqref{L1}--\eqref{L3} given by \cref{thm:wellposed}.
\end{lemma}

\begin{proof}
\emph{Step 1: disintegration.} By (W1), disintegrating the measure $\mu_t(\dd x,\dd a,\dd c,\{k\})\,\dd t$ with respect to $\bnu\otimes\dd t$ gives a probability kernel $u_t(x,a,c,\cdot)$, jointly measurable in $(t,x,a,c)$, such that, for almost every $t$,
\[
\mu_t(\dd x,\dd a,\dd c,\{k\})=u_t(x,a,c,k)\,\bnu(\dd x,\dd a,\dd c).
\] Taking $F=\phi(x,a)\1_{\{c=c',\,k=\ell\}}$ in (W3), with $\phi$ in a countable dense subset of the continuous functions with compact support, shows that, for $\bnu$-almost every $(x,a,c)$ and all $t$ in a countable dense set,
\[
u_t(x,a,c,\cdot)=u_0(x,a,c,\cdot)+\int_0^tu_r(x,a,c,\cdot)\,Q_c\big[a\bar\alpha_r(x),a\lb f(x)\big]\,\dd r .
\]
The right-hand side is continuous in $t$, and we take it as the definition of $u_t(x,a,c,\cdot)$ for every $t$. Since $t\mapsto\mu_t$ is continuous, this version satisfies the first display for every $t$; it coincides with the previous one for almost every $(t,x,a,c)$, so that the integral equation holds for all $t$. This makes sense because, by (W2), $\sum_ku_r=1$ and \cref{lem:area}, $\int_0^T\!\int_\W\bar\alpha_r(x)\,\dd x\,\dd r<\infty$, so that $\int_0^T\bar\alpha_r(x)\,\dd r<\infty$ for almost every $x$. Thus $u$ solves~\eqref{L1} with $\alpha=\bar\alpha$.

\emph{Step 2: the transit measure.} Define $\theta$ by~\eqref{L2} with $\alpha=\bar\alpha$, so that $\theta\in L^1([0,T]\times\W)$. The dispatch term in (W3) is then $\int_0^t\!\int\theta_r(z)G(z,r)\,\dd z\,\dd r$. The equation for $\beta$ is linear with a bounded hazard, and the measure~\eqref{eq:beta} built from this $\theta$ solves it. The difference $\Delta_t$ of two solutions satisfies $\ip{\Delta_t}{G}=-\int_0^t\ip{\Delta_r}{hG}\,\dd r$ for all $G\in C(\W\times[0,T])$, hence, by a monotone class argument, for all bounded measurable $G$. Taking the supremum over $|G|\le1$ for fixed $t$ gives $\|\Delta_t\|_{TV}\le\|h\|_\infty\int_0^t\|\Delta_r\|_{TV}\,\dd r$, so that $\Delta=0$ by Gronwall's lemma. Hence $\beta$ is given by~\eqref{eq:beta}, and therefore $\bar\alpha$ satisfies~\eqref{L3}.

\emph{Step 3: boundedness.} By~\eqref{L2} and \cref{lem:area}, $\theta\le\lb\|f\|_\infty+\bar\alpha$; by~\eqref{L3}, $\bar\alpha\le b+\mathcal K\bar\alpha$, where $b=\|g\|_\infty K_0(\|s_0\|_\infty+\lb\|f\|_\infty T)$ and
\[
\mathcal K\phi(t,x)=\|g\|_\infty\int_0^t\!\!\int_\W\phi(r,z)\,q_{t-r}(z,x)\,\dd z\,\dd r .
\]
By~\eqref{eq:kernel}, applied in both variables, $\mathcal K$ is a positive operator on $L^1$ and on $L^\infty$ of $[0,t]\times\W$, and the norm of $\mathcal K^m$ is at most $(\|g\|_\infty K_0t)^m/m!$. Iterating, $\bar\alpha\le\sum_{i<m}\mathcal K^ib+\mathcal K^m\bar\alpha$, and $\mathcal K^m\bar\alpha\to0$ in $L^1$ since $\bar\alpha\in L^1$. Hence $\bar\alpha\le(I-\mathcal K)^{-1}b$, which is bounded, and $\theta$ is bounded. \Cref{thm:wellposed} concludes.
\end{proof}

\begin{proof}[End of the proof of \cref{thm:main}]
The sequence $(\mu^N,\beta^N)$ is tight, and every limit point is almost surely a weak solution, hence equal to the deterministic $(\mu,\beta)$ of \cref{thm:wellposed} by \cref{lem:weak}. Therefore $(\mu^N,\beta^N)\cvlaw(\mu,\beta)$ in $\mathbb D_T$, and convergence in law to a deterministic limit is convergence in probability. Since $(\mu,\beta)$ is continuous, Skorokhod convergence to it is uniform convergence on $[0,T]$, which gives the second statement.
\end{proof}

\corrandom*

\begin{proof}
By \cref{prop:geometry} and the assumption on the initial condition, every subsequence has a further subsequence along which (G1), (G2) and the convergences of \cref{ass:I} hold almost surely. Along it, \cref{thm:main} applies conditionally on the stations and on the initial state: for every $\eta>0$, the conditional probability that $(\mu^N,\beta^N)$ is at distance more than $\eta$ from $(\mu,\beta)$ in $\mathbb D_T$, for a metric of the Skorokhod topology, tends to $0$ almost surely. By dominated convergence, the unconditional probability tends to $0$ along the sub-subsequence, hence along the whole sequence.
\end{proof}

\section{Stationary points and dimensioning}\label{sec:stationary}

This section describes the stationary points of the limit system, then studies the stationary proportion of problematic stations as a function of the fleet size.

\subsection{Stationary points}
A \emph{stationary point} of the limit, for the fleet size $s$, is a time-independent solution $(u,\theta,\alpha,b)$ of the Markovian form \eqref{L1}, \eqref{L2}, \eqref{eq:markov} of the limit system (\cref{rem:markov}) such that $\int\sum_kk\,u\,\dd\bnu+\iint b=s$. Equivalently, it is a time-independent solution of~\eqref{L1}--\eqref{L3} in which the memory term of~\eqref{L3} runs over $r\in(-\infty,t]$. At such a point, $b(z,y)=\theta(z)g(y)\tau(z,y)$, which is not of the form $s_0(z)g(y)$ unless $\tau$ is constant: the stationary points are not among the initial conditions of \cref{ass:I}, in which the legs in transit at time $0$ have age zero, and a start from them would require an extension of (I2) to legs with prescribed destinations.

\propstationary*

\begin{proof}
By~\eqref{eq:markov}, $b(z,y)=\theta(z)g(y)\tau(z,y)$ and $\alpha(x)=g(x)\,\Theta$, with $\Theta=\int\theta$. The stationary law of $Q_c[a\alpha(x),a\lb f(x)]$ is $\pi_{\rho(x),c}$, with $\rho(x)=\alpha(x)/(\lb f(x))$, which does not depend on $a$. Using the balance relation $1-\pi_{\rho,c}(0)=\rho\,\big(1-\pi_{\rho,c}(c)\big)$ and \cref{lem:area}, \eqref{L2} becomes
\[
\begin{aligned}
\theta(z)&=\int a\Big[\lb f(z)\rho(z)\big(1-\pi_{\rho(z),c}(c)\big)+\alpha(z)\,\pi_{\rho(z),c}(c)\Big]\Gamma_z(\dd a,\dd c)\\
&=\alpha(z)=\Theta\,g(z),
\end{aligned}
\]
which is consistent since $\int g=1$. The mass in transit is
\[
\iint b=\int\theta(z)\int g(y)\tau(z,y)\,\dd y\,\dd z=\Theta\iint g(z)g(y)\tau(z,y)\,\dd z\,\dd y .
\] Writing $\Theta=\lb\vartheta$, the conservation law is~\eqref{eq:theta}. Its right-hand side is continuous and strictly increasing in $\vartheta$, from $0$ to $+\infty$, since $\rho\mapsto m(\pi_{\rho,c})$ is increasing for every $c$; hence $\vartheta$ exists and is unique for every $s>0$. In the homogeneous case with $f=g=1$, $\iint\tau=t_0+\kappa\bar\delta/v$.
\end{proof}

\begin{remark}[Local balance of served flows]\label{rem:balance}
At a stationary point, a station at $x$ with area $a$ and capacity $c$ serves departures at rate $a\lb f(x)\big(1-\pi_{\rho(x),c}(0)\big)$ and docks arriving bikes at rate $a\alpha(x)\big(1-\pi_{\rho(x),c}(c)\big)$. By the balance relation $1-\pi_{\rho,c}(0)=\rho\big(1-\pi_{\rho,c}(c)\big)$ and $\alpha=\rho\lb f$, the two rates are equal. Hence served departures and served arrivals balance at every station, whatever $f$ and $g$: an imbalance of the demand shows in the occupancy laws, not in the served flows.
\end{remark}

By the balance relation, departures plus reroutes balance arrivals locally: the dispatch flux at $x$ is $\lb\vartheta g(x)$. Under asymmetric demand, the load becomes a spatial field $\rho(x)\propto g(x)/f(x)$: stations where trips end more often than they start fill up, and the others empty. The area of the cell cancels at equilibrium because it multiplies both rates of the station queue; it does not cancel in the transient regime (\cref{sec:transient}).

\subsection{The dimensioning problem}\label{sec:dimensioning}
The proof of \cref{thm:dimensioning} rests on the following properties of the function $\phi_c$; the representation~\eqref{eq:cosh} shows at once that a station is least often problematic when its load is one, and how fast this degrades.

\begin{lemma}\label{lem:phi}
For $c\ge1$ and $u\in\R$,
\begin{equation}\label{eq:cosh}
\frac1{\phi_c(e^u)}=\sum_{k=0}^c\frac{\cosh\big((k-\frac c2)u\big)}{2\cosh\big(\frac{cu}2\big)} .
\end{equation}
Hence $\phi_1\equiv1$. For $c\ge2$, the function $u\mapsto\phi_c(e^u)$ is even, smooth, strictly increasing on $[0,\infty)$, with $\phi_c(1)=2/(c+1)$, second derivative $w_c$ at $u=0$, and limit $1$ as $|u|\to\infty$. Moreover, for every $c\ge1$ and $\rho>0$,
\begin{equation}\label{eq:phi-lower}
\phi_c(\rho)\ge1-\min(\rho,1/\rho),
\end{equation}
and there is $\eta_C>0$ such that $\phi_c(e^u)-\frac2{c+1}\ge\eta_C\min(u^2,1)$ for all $u\in\R$ and $2\le c\le C$.
\end{lemma}

\begin{proof}
We have $\phi_c(e^u)=(1+e^{cu})/\sum_ke^{ku}$. Multiplying the numerator and the denominator by $e^{-cu/2}$ gives $2\cosh(cu/2)$ in the numerator and $\sum_ke^{(k-c/2)u}$ in the denominator, which equals $\sum_k\cosh((k-c/2)u)$ by the symmetry $k\mapsto c-k$; this is~\eqref{eq:cosh}. The terms $k=0$ and $k=c$ of~\eqref{eq:cosh} are equal to $\frac12$. For $0<k<c$, set $a=|k-c/2|<b=c/2$; the logarithmic derivative of $\cosh(au)/\cosh(bu)$ is $a\tanh(au)-b\tanh(bu)$, which is negative for $u>0$, since $a\tanh(au)\le a\tanh(bu)<b\tanh(bu)$. For $c\ge2$ there is at least one such term, so the right-hand side of~\eqref{eq:cosh} is even and strictly decreasing on $[0,\infty)$, from $(c+1)/2$ to its limit $1$. For $c=1$ there is none, and $\phi_1\equiv1$. Write $H(u)$ for the right-hand side of~\eqref{eq:cosh}. Since $H'(0)=0$,
\[
\begin{aligned}
H''(0)&=\frac12\sum_{k=0}^c\Big(\big(k-\tfrac c2\big)^2-\tfrac{c^2}4\Big)\\
&=\frac12\Big(\frac{c(c+1)(c+2)}{12}-\frac{(c+1)c^2}4\Big)=-\frac{(c-1)c(c+1)}{12},
\end{aligned}
\]
and the second derivative of $\phi_c(e^u)=1/H(u)$ at $0$ is $-H''(0)/H(0)^2=w_c$. For~\eqref{eq:phi-lower}, if $\rho<1$, then $\phi_c(\rho)\ge\pi_{\rho,c}(0)=(1-\rho)/(1-\rho^{c+1})\ge1-\rho$; the case $\rho>1$ follows from the symmetry $\phi_c(\rho)=\phi_c(1/\rho)$, and the case $\rho=1$ is trivial. Finally, for $2\le c\le C$, the function $u\mapsto(\phi_c(e^u)-\frac2{c+1})/\min(u^2,1)$ is continuous and positive on $\R\setminus\{0\}$, tends to $w_c/2>0$ as $u\to0$ and to $1-\frac2{c+1}>0$ as $|u|\to\infty$; its infimum $\eta_c$ is thus positive, and $\eta_C=\min_{2\le c\le C}\eta_c$.
\end{proof}

\thmdimensioning*

\begin{proof}
By the proof of \cref{prop:stationary}, the right-hand side of~\eqref{eq:theta} is a continuous increasing bijection of $(0,\infty)$ in $\vartheta$, so that $s\mapsto\vartheta(s)$ is a continuous increasing bijection of $(0,\infty)$, and minimising $P$ over $s$ amounts to minimising
\[
\tilde P(\vartheta)=\int\phi_c\big(\vartheta g(x)/f(x)\big)\,\bnu(\dd x,\dd a,\dd c)
\]
over $\vartheta>0$.

(i) Since $0\le\phi_c\le1$ and $\phi_c$ is continuous, $\tilde P$ is continuous by dominated convergence. As $\vartheta\to0$ or $\vartheta\to\infty$, $\phi_c(\vartheta g/f)\to1$ pointwise, since $\pi_{\rho,c}(0)\to1$ as $\rho\to0$ and $\pi_{\rho,c}(c)\to1$ as $\rho\to\infty$; hence $\tilde P\to1$. Since $\bnu(c\ge2)>0$ and $\phi_c<1$ for $c\ge2$, $\tilde P(1)<1$, and the continuous function $\tilde P$ attains its minimum on a compact subinterval of $(0,\infty)$.

(ii) The first inequality follows from \cref{lem:phi}, since $\phi_c\ge2/(c+1)$ and~\eqref{eq:phi-lower}. Since $\phi_c(\rho)=2/(c+1)$ if and only if $\rho=1$ when $c\ge2$, and $\phi_1\equiv1=2/(1+1)$, equality $P(s)=P_{\min}$ holds if and only if $\rho_s=1$ $\bnu$-almost everywhere on $\{c\ge2\}$.

(iii) If $f=g$, then $\rho_s\equiv\vartheta(s)$, and by (ii) and \cref{lem:phi}, $\tilde P(\vartheta)>P_{\min}=\tilde P(1)$ for $\vartheta\ne1$. The unique minimiser is $s^*=s(1)$, and~\eqref{eq:theta} with $m(\pi_{1,c})=c/2$ gives the value of $s^*$. Write $\vartheta=e^u$. By \cref{lem:phi}, $\tilde P(e^u)=P_{\min}+\frac{u^2}2\int w_c\,\dd\bnu+O(u^4)$, since $\phi_c(e^u)$ is even and smooth, uniformly in $c\le C$. On the other hand, $u\mapsto\int m(\pi_{e^u,c})\,\dd\bnu+e^u\Lambda_g$ is smooth, and $\frac{\dd}{\dd u}m(\pi_{e^u,c})$ is the variance of $\pi_{e^u,c}$, which equals $c(c+2)/12$ at $u=0$, the variance of the uniform law on $\{0,\dots,c\}$. Hence $s-s^*=Du+O(u^2)$ with $D=\int\frac{c(c+2)}{12}\,\dd\bnu+\Lambda_g>0$, so that $u=(s-s^*)/D+O(|s-s^*|^2)$, and the expansion of $P$ follows.

(iv) Here $\tilde P(e^v)=\int\phi_c(e^{v+\eps h(x)})\,\dd\bnu$. Let $v_\eps$ be a minimiser. Since $\tilde P(e^{v_\eps})\le\tilde P(1)$ and, by Taylor's formula, $\tilde P(1)\le P_{\min}+C_1\eps^2$, the last statement of \cref{lem:phi} gives
\[
\eta_C\int_{\{c\ge2\}}\min\big((v_\eps+\eps h)^2,1\big)\,\dd\bnu\le C_1\eps^2,
\]
and since $\bnu(c\ge2)>0$ and $|h|\le\|h\|_\infty$, this implies $|v_\eps|\le C_2\eps$ for $\eps$ small enough. For $|v|\le C_2\eps$, Taylor's formula at order three in $v+\eps h(x)$, uniformly in $c\le C$, gives
\[
\Big|\tilde P(e^v)-P_{\min}-\frac12\int w_c\,\big(v+\eps h(x)\big)^2\,\dd\bnu\Big|\le C_3\eps^3 .
\]
The quadratic form $Q(v)=\frac12\int w_c(v+\eps h)^2\,\dd\bnu$ is minimal at $v=-\eps\bar h$, with minimum $\frac{\eps^2}2\int w_c(h-\bar h)^2\,\dd\bnu$, and $Q(v)-Q(-\eps\bar h)=\frac12(v+\eps\bar h)^2\int w_c\,\dd\bnu$. Comparing the minima of $\tilde P(e^v)-P_{\min}$ and $Q$ on $\{|v|\le C_2\eps\}$, which contains $-\eps\bar h$ if $C_2\ge\|h\|_\infty$, gives the first claim, and $\frac12(v_\eps+\eps\bar h)^2\int w_c\,\dd\bnu\le2C_3\eps^3$ gives the second. For $\eps$ bounded away from $0$, both claims hold with a large constant, since $0\le P\le1$ and $v_\eps$ is bounded. Finally, write $\psi_c(u)=\phi_c(e^u)$. Since $\psi_c''$ is Lipschitz, uniformly in $c\le C$, and $\psi_c''(0)=w_c$, for $|v|\le C_2\eps$,
\[
\frac{\dd^2}{\dd v^2}\tilde P(e^v)=\int\psi_c''\big(v+\eps h(x)\big)\,\dd\bnu\ \ge\ \int w_c\,\dd\bnu-C_4\eps,
\]
which is positive for $\eps\le\eps_0$, since $\int w_c\,\dd\bnu\ge\frac29\bnu(c\ge2)>0$. Then $v\mapsto\tilde P(e^v)$ is strictly convex on $[-C_2\eps,C_2\eps]$, which contains all the minimisers, and the minimiser is unique.
\end{proof}

\begin{remark}[Fleet size and regulation]\label{rem:regulation}
Part (ii) separates two sources of problematic stations. The floor $2/(c+1)$ is due to the fluctuations of a balanced station, and the operator lowers it by enlarging the stations. The term $1-\min(\rho,1/\rho)$ is due to the imbalance of the demand; it does not depend on the capacities, and no single fleet size can make it vanish at all stations, since $\vartheta$ multiplies $g/f$ by the same factor everywhere. Only a regulation of the bikes, by trucks or by incentives to the users, which in the model would replace the dispatch flux $\Theta g$ by a flux proportional to $f$, makes $\rho\equiv1$. By (iv), for a small imbalance, the excess due to the demand is a weighted variance of $\log(g/f)$, with weights $w_c\approx c/3$, which grow with the capacity: large stations are seldom problematic under a balanced demand, but they amplify an imbalance. As $c\to\infty$ with $\rho$ fixed, $\phi_c(\rho)\to1-\min(\rho,1/\rho)$, so that for large capacities the lower bound of (ii) is nearly attained, and the cost of an imbalance becomes of first order in $|\log(g/f)|$.
\end{remark}

\begin{remark}[Other criteria]\label{rem:criteria}
The function $P$ counts the stations, and gives the same weight to empty and to full stations. A criterion based on the users is the proportion of requests that are not served,
\[
U(s)=\int_{\mathsf Y}a\,f(x)\,\pi_{\rho_s(x),c}(0)\,\bnu(\dd x,\dd a,\dd c),
\]
since the requests arrive at a station at rate $a\lb f(x)$, and $\int af\,\dd\bnu=1$ by \cref{lem:area}; similarly, the proportion of arrivals that find a full station is $\int a\,g(x)\,\pi_{\rho_s(x),c}(c)\,\dd\bnu$. If the area and the capacity of a station are independent given its position, as in \cref{cor:random}, then, by \cref{lem:area}, $U(s)$ is the integral against $f(x)\,\dd x$ of the mean of $\pi_{\rho_s(x),c}(0)$ over the capacities at $x$, and the area plays no role. If large cells have large stations, the area enters $U$ through this correlation, although the occupancy law of each station does not depend on it. Moreover, a criterion $w_0\pi_{\rho,c}(0)+w_1\pi_{\rho,c}(c)$ with $w_0\neq w_1$ is not minimal at $\rho=1$, and \cref{thm:dimensioning} does not apply to it as stated.
\end{remark}

\begin{remark}[Several optimal fleet sizes]\label{rem:nonunique}
Under a strong imbalance, the optimal fleet size need not be unique, although the load $\vartheta(s)$ is unique for every $s$ (\cref{prop:stationary}, and~\cite[Theorem~1]{FGM12} for clusters). The function $\psi_c(u)=\phi_c(e^u)$ is even and increasing on $[0,\infty)$ by \cref{lem:phi}, but it is not convex: it is bounded by $1$, so that $\psi_c''$ takes negative values at arbitrarily large $u$; for $c=2$, $\psi_2(u)=1-1/(1+2\cosh u)$ is concave for large $|u|$. Consider two clusters of stations of the same capacity $c$ and of the same weight, as in~\cite[Section~5.4]{FGM12}, on which $g/f$ takes the values $\kappa e^{a}$ and $\kappa e^{-a}$, with $a>0$; for instance, $\ell$ is supported by two disjoint regions on which $g/f$ is constant. With $v=\log(\vartheta\kappa)$, the proportion of problematic stations is $\frac12\big(\psi_c(v+a)+\psi_c(v-a)\big)$, an even function of $v$, whose second derivative at $v=0$ is $\psi_c''(a)$. If $\psi_c''(a)<0$, then $v=0$ is a strict local maximum, and the minimisers come in pairs $\pm v^*$ with $v^*>0$: there are two optimal fleet sizes, each of which balances one cluster at the expense of the other. Numerically, $\psi_c''(a)<0$ as soon as the ratio $e^{2a}$ of the loads of the two clusters exceeds $2.25$ for $c=10$ and $1.44$ for $c=30$. For $c=30$ and a ratio $2$, the two minima are at $v^*=\pm0.28$, with a proportion of problematic stations $0.275$, against $0.293$ at $v=0$; at each minimum, the problematic stations make up $0.08$ of the favoured cluster and $0.47$ of the other. This is the phenomenon described in the introduction of~\cite{FGM12} and illustrated in its Section~5.4: under heterogeneity, a fleet size that suits one cluster leaves many problematic stations in the other. Part (iv) shows that this cannot happen for a small imbalance.
\end{remark}

\section{Numerical illustrations}\label{sec:numerics}

We compare the limit with exact simulations of the finite system. In all experiments, the $N$ stations are independent uniform points of $\W$ (the Poisson process conditioned on its number of points), $\lb=1$, $c=10$, $t_0=0$, and $\kappa/v$ is chosen so that $\Lambda=2$ when $f=g=1$. The finite system is simulated exactly, with event-driven exponential clocks; the cell masses $\varphi_i,\psi_i$ and the areas $a_i$ are computed on a regular grid of $800\times800$ points ($1000\times1000$ in \cref{sec:transient}). In the equilibrium experiments, a destination falling in the cell of the origin gives a trip of length zero instead of being redrawn; this changes the departure rates by a factor $1-\gamma_k=1-O(\eps_N^2)$. The code of the simulations is available at~\cite{Moh26}.

\subsection{Equilibrium}\label{sec:equilibrium-num}
The two experiments below test the stationary predictions of \cref{prop:stationary} and \cref{thm:dimensioning} on a finite system, first under balanced demand, then under strongly unbalanced demand. Since \cref{thm:main} holds on finite time intervals, they also provide numerical evidence that the stationary point describes the finite system over long times.

\paragraph{Homogeneous demand.} With $N=1000$ and $f=g=1$, we ran one simulation for each $s\in\{1,\dots,14\}$, on the time interval $[0,150]$, and averaged the occupancy over $[30,150]$. \Cref{tab:equilibrium} compares the proportion of problematic stations and the number of bikes in transit per station with the predictions of \cref{prop:stationary}. The proportions of empty and of full stations are each reproduced to within $0.005$, the proportion of problematic stations to within $0.007$, and its minimum is reached at $s^*=c/2+\Lambda=7$, as predicted by \cref{thm:dimensioning}(iii). The number of bikes in transit per station is a second, independent check. By \cref{prop:stationary}, the fleet splits into $m(\pi_{\rho,c})$ parked bikes and $\rho\Lambda$ bikes in transit per station, the latter being Little's formula for the trips. Since $\Lambda$ is known, the number of bikes in transit measures the load parameter $\rho$ directly, and it tests the role of the distance-dependent trip durations, which enter the equilibrium only through $\Lambda$. It is reproduced to within $0.01$ for every $s$; for instance, at $s=s^*$ it is $1.997$ in simulation, against $\rho\Lambda=2$ for $\rho=1$. To test the absence of an area effect at equilibrium, a longer run ($s=7$, time interval $[0,400]$, averages over $[50,400]$) was split by quintile of cell area: the proportion of empty stations ranges from $0.090$ in the smallest quintile (mean area $0.40$) to $0.093$ in the largest (mean area $1.82$), against $1/11\approx0.091$ predicted.

\begin{table}[ht]
\centering\small
\caption{Homogeneous demand, $N=1000$, $c=10$, $\Lambda=2$: proportion of problematic stations and number of bikes in transit per station, in simulation and in the limit. By \cref{prop:stationary}, the limits are $\pi_\rho(0)+\pi_\rho(c)$ and $\rho\Lambda$, where $\rho$ solves $s=\rho\Lambda+m(\pi_{\rho,c})$.}
\label{tab:equilibrium}
\begin{tabular}{@{}rcccc@{}}
\toprule
& \multicolumn{2}{c}{problematic stations} & \multicolumn{2}{c}{bikes in transit per station}\\
\cmidrule(lr){2-3}\cmidrule(l){4-5}
$s$ & simulation & limit & simulation & limit\\
\midrule
1 & 0.707 & 0.707 & 0.584 & 0.586\\
2 & 0.502 & 0.500 & 1.001 & 1.002\\
4 & 0.278 & 0.277 & 1.495 & 1.497\\
6 & 0.191 & 0.192 & 1.833 & 1.837\\
7 & 0.180 & 0.182 & 1.997 & 2.000\\
8 & 0.185 & 0.191 & 2.172 & 2.175\\
10 & 0.267 & 0.267 & 2.620 & 2.623\\
12 & 0.417 & 0.415 & 3.398 & 3.398\\
14 & 0.576 & 0.577 & 4.739 & 4.731\\
\bottomrule
\end{tabular}
\end{table}

\begin{figure}[ht]
\centering
\includegraphics[width=0.74\textwidth]{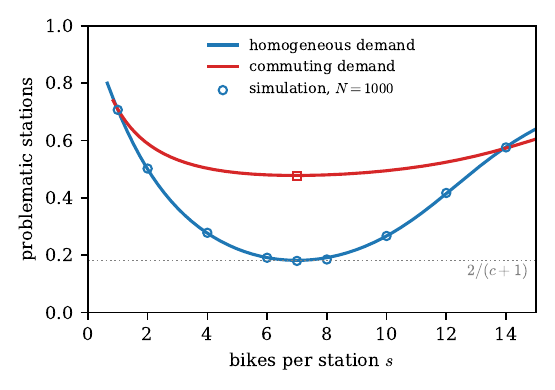}
\caption{Stationary proportion of problematic stations $P(s)$ as a function of the number $s$ of bikes per station (\cref{thm:dimensioning}), for $c=10$ and $\Lambda=2$: homogeneous demand, with the simulations of \cref{tab:equilibrium}, and commuting demand (square: simulation at $s=7$). Dotted line: the floor $P_{\min}=2/(c+1)$ of \cref{thm:dimensioning}(ii).}
\label{fig:dimensioning}
\end{figure}

\paragraph{Commuting demand.} Take $f(x)=1+\frac12\cos2\pi x_1$ and $g(x)=1-\frac12\cos2\pi x_1$, so that users leave the band around $x_1=0$ and go to the band around $x_1=1/2$. With $N=1000$ and $s=7$, on the time interval $[0,400]$ with averages over $[60,400]$, \eqref{eq:theta} gives $\vartheta\approx1.009$. Over $20$ vertical bands of width $1/20$, the mean number of bikes per station differs from the prediction $m(\pi_{\rho(x),c})$, averaged over the band, by at most $0.29$ bike and by $0.07$ bike on average. The proportion of problematic stations is $0.477$ in simulation, against $0.478$ predicted, instead of $0.182$ under homogeneous demand. The translation $x_1\mapsto x_1+\frac12$ exchanges $f$ and $g$, so that the proportion of problematic stations is invariant under $\vartheta\mapsto1/\vartheta$; numerically, its minimum is at $\vartheta=1$, attained for $s^*\approx6.96$, so that $s=7$ is essentially optimal, and no fleet size brings the proportion of problematic stations below $0.478$ (\cref{fig:dimensioning}). The lower bound of \cref{thm:dimensioning}(ii) at $\vartheta=1$ is $0.472$, so that almost all the excess over $2/11\approx0.182$ is due to the imbalance of the demand. Here $|\log(g/f)|$ reaches $\log3$, far beyond the range of the expansion (iv).

In both cases, the stationary point of the limit reproduces the proportion of problematic stations of the system with $N=1000$ stations to within $0.007$. Taken together, the two experiments show that the fleet size sets the mean level of the stations but does not correct an imbalance of the demand: the floor $2/(c+1)$ of \cref{thm:dimensioning}(ii) is reached in the first case and is out of reach in the second.

\subsection{Transient regime}\label{sec:transient}
We now check the dynamics predicted by \cref{thm:main}, where the cell area matters because both rates of the station queue are proportional to it. At time $0$ every station holds $7$ bikes and no bike is in transit; $f=g=1$. By symmetry, the flux $\theta_t$ does not depend on $z$, and the limit system reduces to a Volterra equation for $\theta_t$ coupled with the equations~\eqref{L1} indexed by $a$. We solve it with an explicit scheme of step $0.005$, with $\Gamma$ replaced by the empirical law of the simulated areas, so that the comparison isolates the dynamics, and with the law of the trip duration estimated from $4\cdot10^5$ sampled pairs of uniform points of $\W$.

\begin{figure}[ht]
\centering
\includegraphics[width=\textwidth]{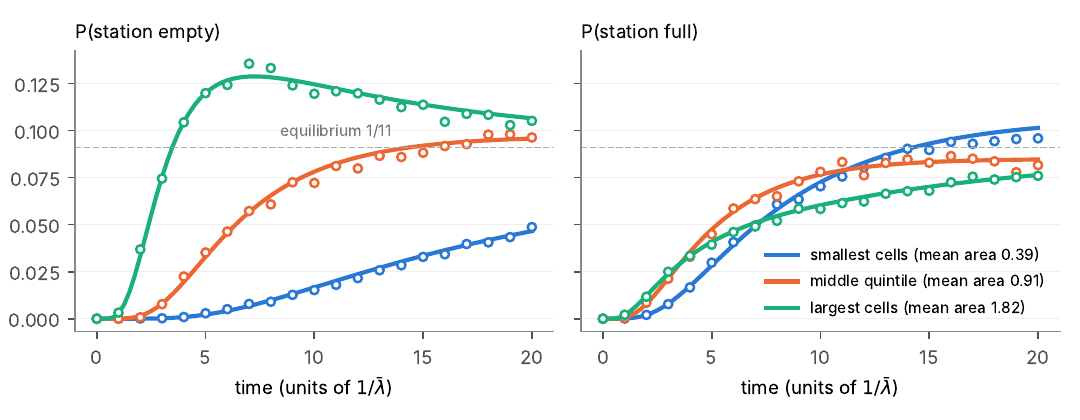}
\caption{Proportion of empty (left) and full (right) stations over time, by quintile of normalised cell area. Lines: limit system. Circles: simulation with $N=8000$ stations, averaged over $5$ independent geometries. Dashed line: equilibrium value $1/11$.}
\label{fig:transient}
\end{figure}

Over $81$ time points in $[0,20]$ and the $5$ area quintiles, the mean absolute difference between simulation and limit is $0.0019$ for the proportion of empty stations and $0.0017$ for the proportion of full stations, with $N=8000$ and $5$ geometries; the largest difference is $0.009$, of the order of the sampling noise. With $N=2000$ and $10$ geometries, the mean difference is $0.003$, and the number of bikes in transit per station is reproduced to within $0.014$. \Cref{fig:transient} shows the area effect predicted by the limit. Large cells drain first, and their proportion of empty stations overshoots to $0.13$ around $t=7$ before relaxing towards $1/11$. Small cells evolve on a time scale about $5$ times longer, of order $1/a$, and at $t=20$ they are still far from equilibrium. In these experiments, the equilibrium does not depend on the area, but the transient regime does, on time scales that inherit the law $\Gamma$.

\section{Discussion}\label{sec:discussion}


\paragraph{Interchange of limits.} \Cref{thm:main} holds on finite time intervals, and the convergence of the stationary distribution of the $N$-th system to the stationary point of \cref{prop:stationary} is not proved here; the simulations of \cref{sec:equilibrium-num} support it. At fixed $N$, the system is a closed network whose nodes are the stations, single-server nodes of capacity $c$, and the links $(k,j)$, infinite-server nodes with mean service time $\tau_{kj}$, with the blocking and rerouting protocol of~\cite{EF98}; its stationary distribution therefore has product form~\cite[Theorem~3.1]{FT17}. The routing matrix $p_{kj}=\gamma_j/(1-\gamma_k)$ has the invariant measure $\gamma_k(1-\gamma_k)$, so that the relative utilisation of station $k$ is proportional to $\gamma_k(1-\gamma_k)/\varphi_k$, close to $g(x_k)/f(x_k)$: the area cancels, in agreement with \cref{prop:stationary}. The equivalence of ensembles of~\cite[Theorem~4.2]{FT17} would then give the asymptotic independence of finitely many stations at stationarity, with marginals $\pi_{\rho(x),c}$, provided its assumptions can be checked in the Poisson--Voronoi geometry, where the service rates $\lb\varphi_k$ are not uniformly bounded since the cell areas are not. The global attractivity of the stationary point for the limit system, which has memory since the trip durations are mixtures of exponentials, is also open.

\paragraph{Other windows and time-dependent demand.} The torus removes boundary effects and keeps the model translation invariant. The proof of \cref{thm:main} only uses the compactness of $\W$, the bound $\sup_x\int_\W\dd z/d(z,x)<\infty$, the boundedness of $\tau$ and the conditions (G1) and (G2), and it does not rely on time-homogeneity. We therefore expect it to apply to a compact convex window of area one, such as the square $[0,1]^2$, and to bounded demand functions $\lb(t)$, $f_t$ and $g_t$ that are piecewise continuous in time, with $f_t$ and $g_t$ continuous in space uniformly in $t$; in the limit system, $\lb f$ is replaced by $\lb(t)f_t$, and $g$ by $g_r$ for the legs created at time $r$. This would cover daily demand profiles; we have not written out the details.

\paragraph{Law of the trip durations.} Given the origin and the destination, the duration of a trip is exponential with mean $\tau(x,y)$, whereas the duration of a ride between two given points is likely to be less variable. Two facts make the results robust to this assumption. First, the stationary points of \cref{prop:stationary}, hence \cref{thm:dimensioning}, depend on the durations only through their means: for general durations, the time-independent solutions of~\eqref{L1}--\eqref{L3} with a memory over $(-\infty,t]$ involve the law of the durations only through $\int_0^\infty q_r\,\dd r=1$ and $\int_0^\infty S(z,r)\,\dd r=\int_\W g(y)\tau(z,y)\,\dd y$. Simulations of the setting of \cref{tab:equilibrium}, with durations of Gamma law with the same means and shape $4$ (coefficient of variation $0.5$) or $0.5$ (coefficient of variation $1.41$), give proportions of problematic stations within $0.003$ of the limit and numbers of bikes in transit per station within $0.013$ of $\rho\Lambda$, for $s\in\{2,4,7,10,12\}$, as with exponential durations. Second, the proof of \cref{thm:main} does not rely on the Markov property of exponential durations, since the legs carry their creation time. Let the duration of a trip from $x$ to $y$ be $\tau(x,y)\xi$, where $\xi$ has mean one and a continuously differentiable density $\phi$ with a bounded hazard rate and with $\phi$ and $u\mapsto u\,\phi'(u)$ bounded, for instance a Gamma law of shape at least $1$ or a log-normal law. We expect the proof to carry over with $q_r(z,x)=\phi(r/\tau(z,x))/\tau(z,x)$; we have not written out the details. The transient regime, in contrast, depends on the whole law of the durations through the kernel $q$.

\paragraph{Rerouting protocol.} A rider who finds the destination full draws a new destination from $g$, as in~\cite{FG16}. This protocol keeps the arrival rates functionals of the empirical measures, and it is the protocol of~\cite{EF98} under which the $N$-th system has product form; a real rider rather rides to a nearby station. At a stationary point, the proportion of arrivals that find a full station is $\int a\,g(x)\,\pi_{\rho(x),c}(c)\,\dd\bnu$ (\cref{rem:criteria}). For a balanced demand ($f=g$) at the optimal fleet size, $\rho\equiv1$ and, in the setting of \cref{cor:random}, this proportion is $\int(c+1)^{-1}\varsigma(\dd c)$, by \cref{lem:area}: for large stations, the protocol concerns few trips. Moreover, with the information given by the mobile applications, users can choose a destination with a free dock before leaving; this is the variant studied in~\cite{FG16} and the second model of~\cite{FGM12}, in which returns go to the non-saturated stations, and it keeps a mean-field structure. Rerouting to a neighbouring station is not addressed in this paper.

\paragraph{Attachment to the nearest station.} The Voronoi cell of a station is its catchment area under the nearest-station rule, which is an idealisation: real users also choose a station according to its surroundings and to the availability displayed by the mobile applications. In the limit system, the normalised area $a$ enters only as a factor that multiplies both rates of a station, that is, as an activity of the station, to which the nearest-station rule gives the law $\Gamma$. A version of \cref{thm:main} for general activity marks, of which the normalised areas of the Voronoi cells would be one example, is left for future work.

\newif\ifacknowledgements
\acknowledgementsfalse
\ifacknowledgements
\section*{Acknowledgements}
The author thanks Laurent Decreusefond, who encouraged her, at her habilitation defence, to bring stochastic geometry into the modelling of vehicle-sharing systems, and Pierre Calka, who pointed her to the works of Baccelli, Klein, Lebourges and Zuyev~\cite{BKLZ97} and of Baccelli and Zuyev~\cite{BZ96}.
\fi

\appendix
\section{The cells of Poisson stations}\label{app:geometry}

In this appendix we prove \cref{prop:geometry}. For a finite configuration $\Xi\subset\W$ and $x\in\Xi$, let $C(x,\Xi)=\{y\in\W:\ d(y,x)\le d(y,z)\ \forall z\in\Xi\}$ be the cell of $x$, and, for $x\in\W$, $A_n(x;\Xi)=n\,|C(x,\Xi\cup\{x\})|$. Let $\Phi$ be a Poisson process of intensity $n\ell$ on $\W$, with points $x_1,\dots,x_N$, so that $N$ has a Poisson law of mean $n$, and let $A_i=A_n(x_i;\Phi)=n|C_i|$, so that $a_i=(N/n)A_i$ and $\sum_iA_i=n$. Let $\ell_{\max}=\max_\W\ell$ and let $\omega_\ell$ be the modulus of continuity of $\ell$. Let $\Gamma$ be the law of $|C(0,\Psi\cup\{0\})|$, where $\Psi$ is a Poisson process of intensity one on $\R^2$; by the Slivnyak--Mecke theorem, this is the law of the area of the typical cell~\cite[Chapter~9]{LP17}. By scaling, if $\Psi$ has intensity $\lambda n$, then $n|C(0,\Psi\cup\{0\})|$ has law $\Gamma^{(\lambda)}$.

We use the Mecke formula~\cite[Theorems~4.1 and~4.4]{LP17}: for measurable $F\ge0$,
\begin{gather*}
\E\sum_{x\in\Phi}F(x,\Phi)=n\int_\W\ell(x)\,\E F(x,\Phi\cup\{x\})\,\dd x,\\
\E\sum_{x\neq y\in\Phi}F(x,y,\Phi)=n^2\iint_{\W^2}\ell(x)\ell(y)\,\E F(x,y,\Phi\cup\{x,y\})\,\dd x\,\dd y .
\end{gather*}

\paragraph{Sectors.} For $x\in\W$, split the plane around $x$ into six closed sectors of angle $\pi/3$ with apex $x$ (in a chart centred at $x$), and let $R(x)$ be the smallest $r\le1/8$ such that each sector contains a point of $\Phi\setminus\{x\}$ in $B(x,r)$, with $R(x)=1/8$ if there is none. If $R(x)<1/8$, then $C(x,\Phi\cup\{x\})\subset B(x,R(x))$, and this cell is determined by the points of $\Phi$ in $B(x,2R(x))$. Indeed, let $y$ with $d(x,y)>r:=R(x)$, and let $z$ be a point of the sector of $y$ with $d(x,z)\le r$; the angle $\phi$ between $y-x$ and $z-x$ is at most $\pi/3$, so
\begin{align*}
|y-z|^2&=|y-x|^2+|z-x|^2-2|y-x||z-x|\cos\phi\\
&\le|y-x|^2-|z-x|\big(|y-x|-|z-x|\big)<|y-x|^2,
\end{align*}
and $y$ is not in the cell of $x$; and a point $y\in B(x,r)$ is closer to $x$ than to any point at distance more than $2r$ from $x$. Since each sector meets $B(x,r)$ in a set of area $\pi r^2/6$, on which the intensity of $\Phi$ is at least $n\ell_{\min}$, for $r\le1/8$,
\begin{equation}\label{eq:sectors}
\P\big(R(x)>r\big)\le6\,e^{-n\ell_{\min}\pi r^2/6}.
\end{equation}
The same holds for $\Phi\cup\{y\}$ in place of $\Phi$, for any $y$ with $d(x,y)>2r$, since the added point does not change the cell of $x$ on $\{R(x)\le r\}$.

\paragraph{Law and moments of $A_n(x;\Phi)$.} Choose $t_n\to\infty$ such that $t_n\le\sqrt n/16$ and $t_n^2\,\omega_\ell(2t_n/\sqrt n)\to0$, which is possible since $\omega_\ell(\delta)\to0$ as $\delta\to0$, and let $r_n=t_n/\sqrt n\le1/16$. Fix $x\in\W$ and work in a chart centred at $x$, in which the torus distance and the Euclidean distance coincide on $B(x,1/4)$. Let $\Psi$ be a Poisson process of intensity $n\ell(x)$ on $\R^2$. The processes $\Phi\cap B(x,2r_n)$ and $\Psi\cap B(x,2r_n)$ can be coupled so that they differ with probability at most
\[
n\int_{B(x,2r_n)}|\ell(y)-\ell(x)|\,\dd y\le4\pi t_n^2\,\omega_\ell(2r_n):
\]
take a Poisson process of intensity $n\max(\ell(y),\ell(x))$ on the ball and thin it independently, with retention probabilities $\ell(y)/\max(\ell(y),\ell(x))$ and $\ell(x)/\max(\ell(y),\ell(x))$ for the same uniform marks; the two thinned processes differ only if a point is kept by one thinning and not by the other, and the mean number of such points is the integral above. Complete both processes independently outside the ball. On the event that the coupling succeeds and $R(x)\le r_n$, the sector radius of $x$ is at most $r_n$ for both processes, and the cells of $x$ in $\Phi\cup\{x\}$ and in $\Psi\cup\{x\}$ are contained in $B(x,r_n)$ and determined by the same points of $B(x,2r_n)$; hence they are equal. By scaling, $n|C(x,\Psi\cup\{x\})|$ has law $\Gamma^{(\ell(x))}$. Therefore, by~\eqref{eq:sectors}, uniformly in $x$,
\begin{equation}\label{eq:tv}
d_{\rm TV}\big(\mathcal L(A_n(x;\Phi)),\,\Gamma^{(\ell(x))}\big)\le\eta_n:=6e^{-\ell_{\min}\pi t_n^2/6}+4\pi t_n^2\,\omega_\ell(2t_n/\sqrt n)\longrightarrow0 .
\end{equation}
Moreover $A_n(x;\Phi)\le n\pi R(x)^2$ on $\{R(x)<1/8\}$, and $A_n(x;\Phi)\le n$ always, so that, by~\eqref{eq:sectors}, $\P\big(A_n(x;\Phi)>t\big)\le6e^{-\ell_{\min}t/6}$ for $t\le n\pi/64$, and for every $p\ge1$,
\begin{equation}\label{eq:moments}
\sup_n\sup_{x\in\W}\E\big[A_n(x;\Phi)^p\big]<\infty .
\end{equation}
In particular $\Gamma$ has finite moments of all orders.

\paragraph{Law of large numbers.} Let $\bnu_{\rm g}(\dd x,\dd a)=\ell(x)\,\dd x\,\Gamma^{(\ell(x))}(\dd a)$. Let $H$ be bounded and measurable on $\W\times(0,\infty)$ and $S_n(H)=\frac1n\sum_iH(x_i,A_i)$. By the Mecke formula and~\eqref{eq:tv},
\[
\E S_n(H)=\int_\W\ell(x)\,\E H\big(x,A_n(x;\Phi)\big)\,\dd x\longrightarrow\int H\,\dd\bnu_{\rm g}.
\]
By the bivariate Mecke formula,
\begin{multline*}
\E\big[S_n(H)^2\big]\le\frac{\|H\|_\infty^2}n\\
+\iint_{\W^2}\ell(x)\ell(y)\,\E\Big[H\big(x,A_n(x;\Phi\cup\{y\})\big)\,H\big(y,A_n(y;\Phi\cup\{x\})\big)\Big]\,\dd x\,\dd y .
\end{multline*}
Let $r'_n=n^{-1/3}$. For $d(x,y)\le4r'_n$, the difference between the integrand and $\E H(x,A_n(x;\Phi))\,\E H(y,A_n(y;\Phi))$ is at most $2\|H\|_\infty^2$, and these pairs have measure at most $16\pi\ell_{\max}r_n'^2$ for $\ell(x)\ell(y)\,\dd x\,\dd y$. For $d(x,y)>4r'_n$, replace each factor by the same quantity multiplied by the indicator of $\{R(x)\le r'_n\}$, respectively $\{R(y)\le r'_n\}$, computed for $\Phi$; by~\eqref{eq:sectors}, this costs at most $24\|H\|_\infty^2e^{-\pi\ell_{\min}n^{1/3}/6}$. The new factors are functions of $\Phi\cap B(x,2r'_n)$ and of $\Phi\cap B(y,2r'_n)$, which are independent, and each has expectation within $6\|H\|_\infty e^{-\pi\ell_{\min}n^{1/3}/6}$ of $\E H(x,A_n(x;\Phi))$, respectively $\E H(y,A_n(y;\Phi))$. Since $\iint\ell(x)\ell(y)\,\E H(x,A_n(x;\Phi))\,\E H(y,A_n(y;\Phi))\,\dd x\,\dd y=(\E S_n(H))^2$, altogether
\[
\operatorname{Var}S_n(H)\le\|H\|_\infty^2\Big(\frac1n+32\pi\ell_{\max}n^{-2/3}+48\,e^{-\pi\ell_{\min}n^{1/3}/6}\Big)\longrightarrow0,
\]
so that $S_n(H)\to\int H\,\dd\bnu_{\rm g}$ in $L^2$.

\paragraph{Proof of \cref{prop:geometry}.} Let $H$ be bounded and Lipschitz, with Lipschitz constant $L_H$. Since $a_i=(N/n)A_i$ and $\sum_iA_i=n$,
\begin{align*}
\Big|\frac1N\sum_iH(x_i,a_i)-S_n(H)\Big|&\le\|H\|_\infty\Big|1-\frac Nn\Big|+\frac{L_H}n\sum_i|a_i-A_i|\\
&=\big(\|H\|_\infty+L_H\big)\Big|\frac Nn-1\Big|,
\end{align*}
which tends to $0$ in probability. Let $\nu^N_{\rm g}=\frac1N\sum_i\delta_{(x_i,a_i)}$ be the empirical measure of positions and areas. Hence $\ip{\nu^N_{\rm g}}{H}\to\ip{\bnu_{\rm g}}{H}$ in probability for every bounded Lipschitz $H$. Let $(H_m)_{m\ge1}$ be a countable family of bounded Lipschitz functions that determines weak convergence on $\W\times(0,\infty)$. From any subsequence one can extract, by a diagonal argument, a further subsequence along which $\ip{\nu^N_{\rm g}}{H_m}\to\ip{\bnu_{\rm g}}{H_m}$ for all $m$ almost surely; along it, $\nu^N_{\rm g}\to\bnu_{\rm g}$ weakly almost surely. This is the convergence in probability of $\nu^N_{\rm g}$ to $\bnu_{\rm g}$ in the weak topology.

For the second moment, $\frac1N\sum_ia_i^2=\frac Nn\cdot\frac1n\sum_iA_i^2$. For $K>0$, $S_n(A^2\wedge K)\to\int(a^2\wedge K)\,\dd\bnu_{\rm g}$ in $L^2$ by the law of large numbers, applied to the bounded function $(x,a)\mapsto a^2\wedge K$; and, by the Mecke formula and~\eqref{eq:moments},
\[
\begin{aligned}
\E\frac1n\sum_i\big(A_i^2-K\big)^+&=\int_\W\ell(x)\,\E\big[\big(A_n(x;\Phi)^2-K\big)^+\big]\,\dd x\\
&\le\frac1K\sup_{n,x}\E\big[A_n(x;\Phi)^4\big]\xrightarrow[K\to\infty]{}0
\end{aligned}
\]
uniformly in $n$, and similarly for $\bnu_{\rm g}$. Hence, in probability,
\[
\frac1N\sum_ia_i^2\longrightarrow\int a^2\,\dd\bnu_{\rm g}=\int a^2\,\Gamma(\dd a)\int_\W\frac{\dd x}{\ell(x)} .
\]

For the capacities, let $H$ be bounded and continuous on $\mathsf Y$. Conditionally on $\Phi$, the capacities are independent with law $\varsigma$, so that $\frac1N\sum_iH(x_i,a_i,c_i)$ has conditional mean $\frac1N\sum_i\sum_c\varsigma(c)H(x_i,a_i,c)$, which converges in probability to $\int H\,\dd(\bnu_{\rm g}\otimes\varsigma)$ by the previous paragraph, and conditional variance at most $\|H\|_\infty^2/N$. With the same diagonal argument, $\nu^N\to\bnu=\bnu_{\rm g}\otimes\varsigma$ weakly in probability. This measure satisfies (G3) with the density $\ell$, $\kappa_x=\Gamma^{(\ell(x))}\otimes\varsigma$ and $\int a^2\,\Gamma_x(\dd a,\dd c)=\ell(x)\int a^2\,\Gamma^{(\ell(x))}(\dd a)=\int a^2\,\Gamma(\dd a)/\ell(x)\le\int a^2\,\Gamma(\dd a)/\ell_{\min}$.

For the bound on $\eps_N$, let $m=\lfloor\sqrt{n\ell_{\min}/(2\log n)}\rfloor$ and $\ell_n=1/m$, and partition $\W$ into $m^2$ squares of side $\ell_n$. Suppose that every square contains a station. For $y\in C_i$, let $x'$ be a station in the square of $y$; then $d(y,x_i)\le d(y,x')\le\sqrt2\,\ell_n$, so that $\operatorname{diam}C_i\le2\sqrt2\,\ell_n$ for all $i$. Moreover, since $n\ell_{\min}\ell_n^2\ge2\log n$,
\[
\P(\text{some square is empty})\le m^2e^{-n\ell_{\min}\ell_n^2}\le m^2n^{-2}\longrightarrow0 .
\]
Since $\ell_n\sim\sqrt{2\log n/(n\ell_{\min})}$ and $N/n$ tends to $1$ in probability, the bound $\eps_N\le5\sqrt{\log N/(\ell_{\min}N)}$ holds with probability tending to one. Sharp asymptotics for the largest circumradius in the homogeneous case are given in~\cite{CC14}. \qed

\end{document}